\documentclass[numbers,webpdf]{template}%

\graphicspath{{Fig/}}

\usepackage[caption=false]{subfig}
\usepackage{xcolor}
\usepackage{dirtytalk}

\theoremstyle{thmstyletwo}%
\allowdisplaybreaks
\numberwithin{equation}{section}
\algrenewcommand\algorithmicrequire{\textbf{Input:}}
\algrenewcommand\algorithmicensure{\textbf{Output:}}

\begin{document}
\raggedbottom

\copyrightyear{}
\copyrightstatement{}
\firstpage{1}


\title[Electrostatic Equivalence for Charged 2D Domains]{Electrostatic Equivalence for Charged 2D Domains via AAA Rational Approximation}

\author{Ethan J. Hadley*
\address{\orgdiv{School of Engineering Mathematics and Technology}, \orgname{University of Bristol}, \orgaddress{\street{Ada Lovelace Building, University
Walk}, \postcode{BS8 1TW}, \state{Bristol}, \country{UK}}}}
\author{Isaac V. Chenchiah
\address{\orgdiv{School of Mathematics}, \orgname{University of Bristol}, \orgaddress{\street{Fry Building, Woodland Road}, \postcode{BS8 1UG}, \state{Bristol}, \country{UK}}}}
\author{Ryan A. Palmer
\address{\orgdiv{School of Engineering Mathematics and Technology}, \orgname{University of Bristol}, \orgaddress{\street{Ada Lovelace Building, University
Walk}, \postcode{BS8 1TW}, \state{Bristol}, \country{UK}}}}

\authormark{E. J. Hadley, I. V. Chenchiah, R. A. Palmer}

\corresp[*]{Corresponding author: \href{email:ad25876@bristol.ac.uk}{ad25876@bristol.ac.uk}}

\received{3rd}{12}{2026}


\abstract{In the present work, we demonstrate how a continuous charge distribution, supported on a complex domain, can be accurately reproduced by a finite collection of complex point charges for a variety of charge density distributions 
and domains. 
This is inspired by work on mother bodies and has broader relevance to potential-field geophysics, potential theory, fluid dynamics and diffusive fields. These equivalent complex point charges are computed using the AAA (adaptive Antoulas–Anderson) algorithm, whose poles and residues give the locations and strengths of the charges. The field produced by these charges is sufficiently accurate when compared with solutions generated within the continuous setting for a wide range of geometries, solved via standard adaptive quadrature techniques. For ellipses, where the AAA algorithm delineates a branch cut by simple poles, we provide an analytic approximation for the expected residues of these poles. }


\maketitle

\section{Introduction}
In two dimensions, the fields that arise in a myriad of physical phenomena, including electrostatics, gravitation and diffusion, decay as an inverse power of the distance. These fields take the standard form of
\begin{align}\label{genintegral}
    \mathcal{F}(w)=\int_{\Omega}\frac{\rho(z)}{w-z}dA(z),
\end{align}
where $\Omega$ is a two-dimensional domain representing an object, and $\rho$ is a density distribution. In general, \eqref{genintegral} cannot be evaluated in closed form, with the exception of simple geometries such as discs and ellipses \cite{kellogg1967foundations} and the special class of quadrature domains \cite{gustafsson2005quadrature}. Yet, the boundaries of naturally occurring and engineered shapes are rarely this simple; they frequently feature geometric complexities such as cusps and corners, at which the field exhibits singular behaviour \cite{grisvard2011elliptic}. In practice, therefore, accurate computation of the near-field is often undertaken by numerical techniques, such as the finite element method (FEM) \cite{BrennerScott2008} or numerical quadrature formulae \cite{DavisRabinowitz1984, Dunavant1985, SOMMARIVA2009886}. 

Recent advances in rational approximation motivate the approach taken here. In particular, we use the AAA (adaptive Antoulas-Anderson) algorithm, a greedy algorithm for determining rational approximations \cite{Nakatsukasa_2018}. Our use of the AAA algorithm is largely inspired by \cite{harris2025modeling}, where it is used to calculate electric fields by solving a two-domain Laplace problem, to great success when compared with FEM.

Relatedly, we know that there exist distinct geometries that are electrically identical. The canonical example is the disc carrying uniformly-distributed unit charge. By the mean value theorem, this distribution produces the same external electric field as a unit charge placed at the disc's centre. This means that measurements of the external electric field alone cannot distinguish a point charge from a uniformly charged disc (or indeed from any other source with the same exterior field). 

The question of whether different bodies produce equivalent exterior fields has long been studied in inverse potential theory.  
For example, following from the mean value theorem, bodies with different charge distributions and/or shape can be electrostatically or gravitationally equivalent. In \cite{zidarov1990inverse}, such equivalent bodies are studied systematically, and categorised by their \say{mother bodies}. A mother body is a positive measure 
supported on a zero-area subset of $\Omega$ whose logarithmic potential matches that of the area measure on $\Omega$. This can be thought of as a skeleton of the potential \cite{Gustafsson2017}. An analogue for conductors, as opposed to shapes with fixed charge densities, has recently been developed: an \say{electrostatic skeleton} \cite{lundberg2015electrostatic} is a positive measure on a zero-area subset of $\Omega$ whose exterior potential is that of the equilibrium charge on $\partial\Omega$ (i.e.\ the charge distribution which minimises electrostatic energy).

In the present work, we seek discrete electrostatic equivalents of bodies with prescribed charge densities. These equivalents will take the form of collections of complex point charges whose electric field accurately reproduces the electric field due to the input charge density 
and domain. 
The idea of representing a field by a finite set of sources underlies the equivalent-source technique of potential-field geophysics \cite{dampney1969equivalent}, where the source locations are often fixed in advance, and the strengths are determined by least squares. In our approach, the locations and strengths of the point sources are determined by the AAA algorithm.

\section{A Cubature Rule for Electrostatics}
\subsection{Problem Formulation}
Let $\Omega\subset\mathbb{C}$ be a Jordan domain with piecewise-$C^1$ boundary and $\rho\in C(\overline{\Omega}, \mathbb{R})$ a prescribed charge density with total charge $Q=\int_\Omega\rho\,dA$. The logarithmic potential $V$ is the unique $C^1$ solution of
\begin{subequations}
\begin{align}
  \Delta V &=
    \begin{cases}
        -2\pi\rho & \text{ in } \Omega, \\
        0 & \text{ in } \mathbb{C}\setminus\overline\Omega,
    \end{cases} \\
  [V] &= [\partial_n V] = 0 \quad \text{on } \partial\Omega, \\
  V(w) &= -Q\log|w| + O(|w|^{-1}) \quad \text{ as } |w|\to\infty,
\end{align}
\end{subequations}
where $[\cdot]$ denotes the jump across $\partial\Omega$, exterior minus interior, and $\partial_n$ is the outward normal derivative. Then, the electric field, $E=-\nabla V$, is given by 
\begin{align}\label{fieldexpr}
    E_x-iE_y =\int_\Omega \frac{\rho(\xi)}{w-\xi}\,dA(\xi),
\end{align}
which is analytic in $\mathbb{C}\setminus\overline\Omega$.

The problem we consider is this: find a finite  number of nodes $z_j \in \Omega$, with corresponding weights $q_j \in \mathbb{C}$, such that the expression for the electric field in~\eqref{fieldexpr} can be approximated on $\mathbb{C}\setminus\overline\Omega$ by 
\begin{equation*}
\sum \frac{q_j}{w - z_j}.
\end{equation*}
In other words, we seek to approximate the electric field due to the charge distribution $\rho$ supported on $\Omega$ by a finite collection of complex point charges in $\Omega$.

\subsection{The Generalised Schwarz Function}

Our starting point is the recent work \cite{zavalani2026cubaturerationalapproximation}, in which a method is formulated for evaluating complex area integrals of the form
\begin{align}\label{integral}
    I=\int_\Omega f(z)\rho(z,\overline{z})\,dA(z),
\end{align}
where $\Omega$ is a Jordan domain, $f$ is an analytic function and $\rho$ is a continuous function for which there exists a function $S:\mathbb{C}^2 \to \mathbb{C}$ such that 
\begin{align}
    \frac{\partial S(z,w)}{\partial w}=\rho(z,w), \qquad z,w\in\overline{\Omega}.
\end{align}
We will refer to $S$ as the $\partial_w-$antiderivative of $\rho$. This allows us to define
\begin{subequations}
\begin{align}
\rho^*(z) &:= \rho(z,\overline{z}), \\
S^*(z) &:= S(z,\overline{z}),
\end{align}
\end{subequations}
where $S^*$ is the $\overline{\partial}-$antiderivative of $\rho^*$. Let $S_{\partial\Omega}$ be a function that is analytic in a neighbourhood of $\partial\Omega$, with the property that
\begin{align}\label{genSchwarzFunc}
    S_{\partial\Omega}(z) \dot{=} S^*(z), 
\end{align}
where $\dot{=}$ denotes equality on the boundary $\partial\Omega$. Following \cite{graven2025quadraturedomainsfabertransform}, we call such a function the \say{generalised Schwarz function}. Let $R(z)$ be a rational approximation of $S_{\partial\Omega}(z)$. From the cubature rule developed in \cite{zavalani2026cubaturerationalapproximation}, the integral $I$ can be approximated by 
\begin{align}\label{cubature}
    \tilde{I} = \pi \sum_{z_j\in\Omega}\text{Res}(R,z_j)f(z_j),
\end{align}
where $z_j$ are the poles of $R$ inside $\Omega$. The evaluation of the integral in \eqref{integral} is now reduced to determining the residues and poles of the function $R$. This can be easily achieved using the AAA algorithm.

For the special case of uniform unit charge density, $\rho^*(z)=1$, the generalised Schwarz function reduces to the Schwarz function, which is the function satisfying
\begin{align}\label{schwarz}
    S_0(z)=\bar z,\qquad z\in\Gamma,
\end{align}
for a Jordan curve $\Gamma$. The Schwarz function is analytic on an open neighbourhood of $\Gamma$ when $\Gamma$ is real-analytic, and exists uniquely for analytic curves \cite{AharonovShapiro1976}. In what follows, the Schwarz function $S_0$ associated with a domain $\Omega$ is that obtained by taking $\Gamma = \partial\Omega$ in \eqref{schwarz}. The function is generally not analytic within $\Omega$, leading to the appearance of singularities when it is extended into $\Omega$. The domains for which it extends meromorphically to all of $\Omega$ are the (unweighted) quadrature domains \cite{gustafsson2005quadrature}. In \cite{trefethen2025numericalcomputationschwarzfunction}, the AAA algorithm samples the Schwarz function on $\Gamma$, and returns a rational approximation of the Schwarz function, achieving an absolute error below $10^{-8}$ near the curve.

\subsection{Electrostatics}

Next we show how the approximation~\eqref{cubature} 
can be applied to electrostatics. When $\Omega$ is a Jordan domain and $\rho^*$ a charge distribution supported on $\Omega$, the two-dimensional electric field external to $\Omega$ is given by 
\begin{align}\label{OGEfield}
    E_{\rho^*}(w)=\int_{\Omega} \rho^*(\xi)\frac{w-\xi}{|w-\xi|^2}dA(\xi)=\int_{\Omega} \frac{\rho^*(\xi)}{\overline{w}-\overline{\xi}}dA(\xi), \qquad w\in\mathbb{C}\setminus\overline{\Omega}.
\end{align}
When $\rho^*$ is real, this becomes,
\begin{align}\label{realEfield}
    \overline{E_{\rho^*}(w)}=\int_{\Omega} \frac{\rho^*(\xi)}{w-\xi}dA(\xi).
\end{align}
Since the function (sometimes referred to as the Cauchy kernel)
\begin{align} \label{Cauchykernel}
    f(\xi)=\frac{1}{w-\xi}
\end{align}
is analytic for $w\in \mathbb{C}\setminus\overline{\Omega}$, we can invoke \eqref{cubature} to approximate $E_{\rho^*}$, leading to the \say{cubature rule},
\begin{align}\label{maineq}
    \overline{E_{\rho^*}(w)}\approx\pi \sum_{z_j\in\Omega}\frac{\text{Res}(R,z_j)}{w-z_j}, \qquad w\in\mathbb{C}\setminus\overline{\Omega}.
\end{align}
The right hand side, up to conjugation, is the electric field due to a finite collection of complex point charges $\{\pi \text{Res}(R,z_j)\}$ located at $\{z_j\}$ for $j=1,\dots,N$; the cubature rule replaces the integral representation of the electric field by a weighted sum, determined by a set of complex nodes and corresponding complex weights.

In this paper, we investigate how this cubature rule for electrostatics compares with adaptive Gauss–Kronrod quadrature (AQ) \cite{shampine2008vectorized}, a standard numerical integration technique that we use to evaluate \eqref{realEfield}. Note that our construction of $\rho^*$ allows us to write
\begin{align}
    \overline{E_{\rho^*}(w)}=\int_{\Omega} \frac{\rho^*(\xi)}{w-\xi}dA(\xi)=\int_{\Omega}\frac{\partial}{\partial\overline{\xi}}\left(\frac{S^*(\xi)}{w-\xi}\right)dA(\xi)=\frac{1}{2i}\int_{\partial\Omega}\frac{S^*(\xi)}{w-\xi}\,d\xi,
\end{align}
where the third equality follows from the complex form of Green's theorem \cite{Gamelin2001}. Thus, we can use AQ on the above line integral for efficient computation.

\paragraph{The Electric Potential}
While this paper focuses on the electric field, the electric potential $V$, that obeys $E=-\nabla V$, is also easily obtained from this construction. Consider the function
\begin{align}
    F(w):= -\pi \sum_{z_j\in\Omega} \text{Res}(R,z_j)\log(w-z_j).
\end{align}
By construction, $F$ is differentiable away from its poles, with derivative
\begin{align}
F'(w) = -\overline{E_{\rho^*}(w)}.
\end{align}
Writing
\begin{align}
    F(x,y)=\phi(x,y)+i\psi(x,y),
\end{align}
we obtain,
\begin{align}
F'(w)=\phi_x+i\psi_x=\phi_x-i\phi_y=-\overline{E_{\rho^*}(w)},
\end{align}
by the Cauchy-Riemann equations. It follows that $E=-\nabla\phi$, so $\phi=\text{Re}F$ is our potential. Explicitly,
\begin{align}
    \phi(w)=-\pi\ \text{Re}\left(\sum_{z_j\in\Omega} \text{Res}(R,z_j)\log(w-z_j)\right).
\end{align}
When the residues are real, the potential reduces to
\begin{align}
    \phi(w)=-\pi\ \sum_{z_j\in\Omega} \text{Res}(r,z_j)\log|w-z_j|,
\end{align}
which is single-valued and harmonic away from the points $z_j$, where it has logarithmic singularities.

\subsection{Algorithm}
Our cubature method is summarised in Algorithm \ref{alg:aaa-charges}. Before proceeding, we remark briefly on the AAA algorithm. The algorithm takes a sample of a function $F$ at points on a boundary, and returns a rational approximation of $F$. The poles are found by the AAA algorithm, while the residues are computed by a least squares fit. We will not dwell further on the details of the workings of the algorithm, which can be found in \cite{Nakatsukasa_2018}, but rather on the parameters that control termination of the algorithm, \texttt{tol} and \texttt{mmax}. The tolerance, \texttt{tol}, is the relative error of the approximant evaluated at the boundary points compared with the desired output at which the algorithm will stop running. If this tolerance is not reached for $n$ poles, a pole will be added until the tolerance is met or $n = mmax-1$ poles are reached. Unless stated otherwise, we will be using the default tolerance of \texttt{tol} $=10^{-13}$, while increasing \texttt{mmax} to $600$. We will use \texttt{cleanup} to remove spurious poles, with a tolerance of $1\times10^{-8}$.

Note that the method used to compute the residues has changed several times in the Chebfun implementation of AAA. Throughout most of this paper we use the method introduced in August 2025,\footnote{Chebfun commit \texttt{b91202e}.} in which the residues are computed by a least-squares fit. For the examples in Section \ref{sec:cuspsandcorners}, we instead use the method employed before August 2025, in which the residues are computed from the barycentric representation using the standard formula for the residue at a simple pole, $\operatorname{Res}_{z=w_j} R = n(w_j)/d'(w_j)$. We explain the reasons for this choice, and compare the two approaches, in Section \ref{sec:residuecalcs}.
\begin{algorithm}[t]
\caption{Electrostatic equivalent charges via the AAA algorithm}
\label{alg:aaa-charges}
\begin{algorithmic}[1]
\Require Boundary parametrisation $\gamma:[0,2\pi)\to\partial\Omega$; the charge density $\rho^*$; number of sample points $M$;
  AAA parameters \texttt{tol}, \texttt{mmax} and cleanup tolerance.
\Ensure Nodes $\{z_j\}_{j=1}^N\subset\Omega$ and charges $\{q_j\}_{j=1}^N\subset\mathbb{C}$.
\State Form $S^*$ with $\partial S^*/\partial\bar z=\rho^*$
\State Sample $Z_i=\gamma(t_i)$, $i=1,\dots,M$.
\State Set $F_i=S^*(Z_i)$, $i=1,\dots,M$.
\State $[\,R,\ \{z_k\},\ \{c_k\}\,]=\mathrm{AAA}(F,Z;\ \texttt{tol},\texttt{mmax})$, with cleanup, where $R$ is the rational approximant, $z_k$ are the poles and $c_k$ are the corresponding residues.
\State Retain only the poles $z_j\in\Omega$, $j=1,\dots,N$, and the corresponding residues $c_j$.
\State Set $q_j=\pi c_j$, $j=1,\dots,N$.
\State \Return $\{z_j\}$, $\{q_j\}$.
\end{algorithmic}
\textbf{Evaluation.} For $w\in\mathbb{C}\setminus\overline\Omega$, the conjugate of the electric field is given by  $\overline{E(w)}\approx\sum_{j=1}^N q_j/(w-z_j)$.
\end{algorithm}

\subsection{Error Analysis}
An a posteriori error indicator for the general cubature rule \eqref{cubature} is derived in \cite{zavalani2026cubaturerationalapproximation}, which can be applied here. Let $\mathcal{F}$ be a field as before, and let $R$ be a rational approximation of $S_{\partial\Omega}$, taking the standard form
\begin{align}
    R(z)=\sum_{z_j\in\Omega}\frac{c_j}{z-z_j}+\sum_{z_j\notin\Omega}\frac{d_j}{z-z_j}+p(z),
\end{align}
where $p(z)$ is a polynomial. We denote our approximation for $\mathcal{F}$ by $\tilde{\mathcal{F}}$, where
\begin{align}    \tilde{\mathcal{F}}(z)=\pi\sum_{z_j\in\Omega}\frac{c_j}{z-z_j}.
\end{align}
Then, with
\begin{align}
\varepsilon := \max_{z\in\partial\Omega}|R(z)-S^*(z)|,
\end{align}
by \cite[Theorem 2.1]{zavalani2026cubaturerationalapproximation}, we obtain, 
\begin{align}\label{bound}
    |\mathcal{F}-\tilde{\mathcal{F}}|(z) \leq \frac{\varepsilon}{2} \frac{|\partial\Omega|}{d(z)},
\end{align}
where $|\partial\Omega|$ is the length of the boundary and $d(z):=\text{dist}(z,\partial\Omega)$ is the shortest distance of a point $z$ to the boundary $\partial\Omega$. This bound becomes large near the boundary; we will see in the examples that follow, that the accuracy in the approximation suffers near the boundary as a result. The bound is also controlled by the accuracy of the AAA approximation on the boundary $\partial\Omega$ through the $\varepsilon$ term. Note that \texttt{tol} only restricts the error in the approximated boundary points, so $\varepsilon$ will in general be larger. 

We show how the far-field relative error of the cubature rule is related to the relative error of the total charge $Q$. By the complex Green's theorem, we can write
\begin{align}
    Q=\int_{\Omega}\rho^*(\xi)dA(\xi)=\frac{1}{2i}\int_{\partial\Omega}S^*(\xi)d\xi,
\end{align}
which can be approximated by $Q_n$, given by
\begin{align}
    Q_n:=\pi\sum_{j=1}^nc_j=\frac{1}{2i}\int_{\partial\Omega}R(z)dz.
\end{align}

Then,
\begin{align}
    \begin{aligned}
    z(\mathcal{F}(z)-\tilde{\mathcal{F}}(z))&=\frac{z}{2i}\int_{\partial\Omega}\frac{S_{\partial\Omega}(\xi)-R(\xi)}{z-\xi}d\xi \\ &=\frac{1}{2i}\int_{\partial\Omega}\frac{S_{\partial\Omega}(\xi)-R(\xi)}{1-(\xi/z)}d\xi\\
   &=\frac{1}{2i}\sum_{k=0}^{\infty}\frac{1}{z^k}\int_{\partial\Omega}\xi^k(S_{\partial\Omega}(\xi)-R(\xi))\ d\xi \\
   &\xrightarrow[|z|\rightarrow\infty]{} \frac{1}{2i}\int_{\partial\Omega}(S_{\partial\Omega}(\xi)-R(\xi))\ d\xi
   &= Q - Q_n.
   \end{aligned}
\end{align}

With the same calculation for $z\mathcal{F}(z)$, when $|Q| \neq 0$, we obtain an expression for the far field relative error,
\begin{align}
    \lim_{|z|\rightarrow\infty}\frac{|\mathcal{F}(z)-\tilde{\mathcal{F}}(z)|}{|\mathcal{F}(z)|}=\frac{|Q-Q_n|}{|Q|}.
\end{align}
In other words, the relative error in the electric field saturates to the constant relative error of the charge in the far field. This can offer a useful diagnostic.

\section{Applications}
\subsection{Weighted Quadrature Domains} \label{sec:WQD}

Following \cite{graven2025quadraturedomainsfabertransform}, we call a Jordan domain $\Omega$ a weighted quadrature domain (WQD) with respect to some weighting $\rho^*$ if the generalised Schwarz function $S_{\partial\Omega}$ is meromorphic. In the case where the only poles of $S_{\partial\Omega}$ are simple, this means that there exists a finite set of poles $\{z_j\}$ and residues $\{c_j := \text{Res}(S_{\partial\Omega},z_j)\}$ for which \eqref{cubature} exactly equals the complex area integral \eqref{integral}. Explicitly, we obtain a \say{quadrature identity} of the form
\begin{align}\label{QI}
    \int_{\Omega} f(z)\rho^*(z)\,dA(z)=\pi\sum_{j}c_jf(z_j),
\end{align}
for any $f$ analytic in $\Omega$. We call the poles of the generalised Schwarz function the quadrature nodes, and their associated residues the quadrature weights.

\paragraph{Example 1.}
The unit disc $\mathbb{D}$ is a weighted quadrature domain for axisymmetric weights $\lambda(r)=r^{\alpha}$ for $\alpha>-2$. To see this, observe that
\begin{align}\label{circleQI}
    \int_{\mathbb{D}}f\lambda \,dA = \int_0^1\int_0^{2\pi}f(re^{i\theta})d\theta \,\lambda(r)r\,dr=2\pi f(0)\int_0^1r\lambda(r)\,dr,
\end{align}
where in the second equality we have used the mean value property for analytic functions. It follows immediately that the unit disc is a weighted quadrature domain for any axisymmetric weight $\lambda$ with quadrature node $z_0=0$ and weight
\begin{align}
    2\int_0^1r\lambda(r)\,dr = \frac{2}{\alpha+2}.
\end{align}

We can obtain the same result via the generalised Schwarz function: a $\overline{\partial}-$antiderivative $S^*(z)$, that satisfies $\frac{\partial S^*}{\partial \overline{z}}=\lambda$, is given by
\begin{subequations}
\begin{equation}
S^*(z)=\frac{2}{\alpha +2}\overline{z}|z|^{\alpha},
\end{equation}
which equals
\begin{equation}
S_{\partial\Omega}(z)=\frac{2}{\alpha+2}\frac{1}{z},
\end{equation}
\end{subequations}
on the boundary of the disc. By \eqref{cubature} and \eqref{circleQI},
\begin{align}
    \int_{\mathbb{D}} f\lambda \, dA = \pi\,\text{Res}(S_{\partial\Omega},0)f(0)=\frac{2\pi}{\alpha +2}f(0).
\end{align}
This can also be reproduced directly by the AAA algorithm. In MATLAB, using the Chebfun toolbox, the code snippet given below can confirm this for a given $\alpha$.
\begin{verbatim}
    z = exp(1i*(1:1000));
    sch = @(w) 2/(alpha+2) .* conj(w) .* abs(w) .^ alpha;
    [~, poles, residues] = aaa(sch(z(:)), z(:));
\end{verbatim}
For $\alpha=0.5$, the above code confirms the pole and residue to an error less than $10^{-15}$.

\paragraph{Example 2.}
Let $a\in\mathbb{Z_+}$, $|\xi_0|<1$ and $\varphi$ be the analytic map from the unit disc to a smooth Jordan domain $\Omega$, given by
    \begin{align}\label{PQD}
        \varphi(w)=\frac{Cw}{(1-w\overline{\xi_0})^{1/a}},
    \end{align}
for constant $C$. The domain $\Omega$ is a weighted quadrature domain for the weight $\rho^*(w)=|w|^{2(a-1)}$, with one quadrature node, if $0<|\varphi(\xi_0)|^{2a}<a^2c$ for some $c>0$. For an appropriate choice of $C$, the quadrature node lies at $\varphi(\xi_0)$ with weight $c$ \cite{graven2025quadraturedomainsfabertransform}.
    
    
    \begin{figure}
    \centering
    \includegraphics[width=0.5\linewidth]{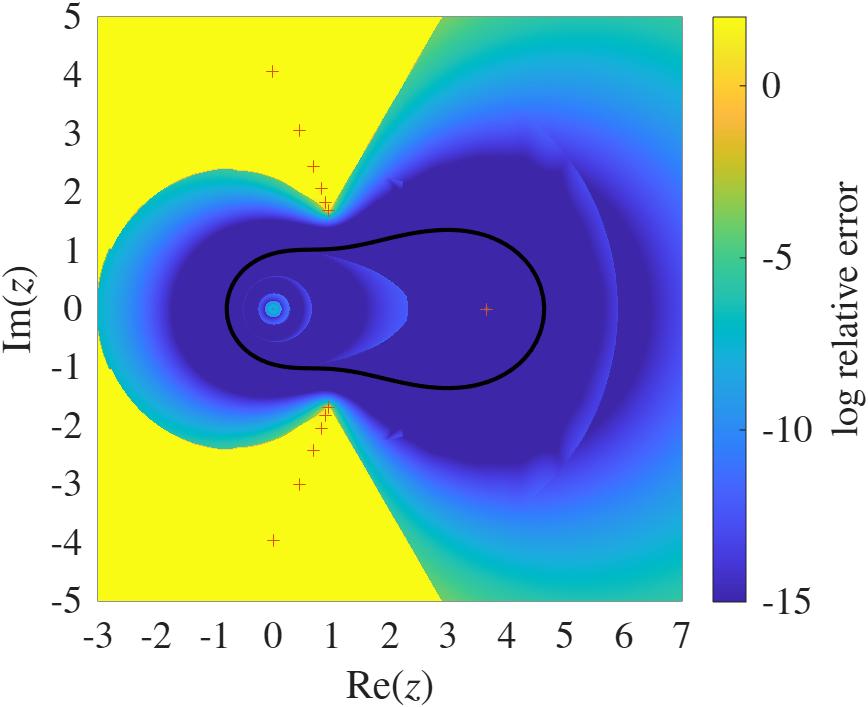}
    \caption{The weighted quadrature domain associated with the conformal mapping in \eqref{PQD}, for $C=1$, $a=3$ and $\xi_0=0.99$. The colour legend shows the logarithm of the relative error for the generalised Schwarz function estimated by the AAA algorithm, with the true function calculated in \eqref{modifiedschwarz}. The red crosses show the poles generated by the AAA algorithm.}
    \label{fig:PQDerror}
    \end{figure}
Equipped with this explicit construction of a weighted quadrature domain, we proceed by calculating the generalised Schwarz function $S_{\partial\Omega}$ as a function of $w\in\mathbb{D}$, as
    \begin{align}\label{modifiedschwarz}
    S_{\partial\Omega}(w)=\frac{\frac{1}{a}C^{2a-1}}{(1-w\overline{\xi_0})^{1-1/a}(w-\xi_0)}.
    \end{align}

The error of the approximation of the generalised Schwarz function given by the AAA algorithm compared with the real generalised Schwarz function is small inside the curve. In Figure \ref{fig:PQDerror}, this is plotted for the parameters $C=1$, $a=3$ and $\xi_0=0.99$. We use a numerically calculated inverse of \eqref{PQD} denoted $w(z)$ substituted in \eqref{modifiedschwarz} so that the resulting expression is valid in the weighted quadrature domain. We see good agreement inside the domain, showing that the quadrature node and weight can be accurately approximated. Outside of the domain, there lie two symmetric strings of poles above and below the domain, delineating branch cuts, around which the error is much higher. Singularities other than poles are to be expected here, as the generalised Schwarz function is no longer meromorphic in this region. 

For $w\in\mathbb{D}$, \eqref{modifiedschwarz} shows that $S_{\partial\Omega}(w)$ has a simple pole at $\xi_0$ with residue $\Xi$ given by
\begin{align}
    \Xi=\tfrac{1}{3}(1-|\xi_0|^2)^{-2/3}.
\end{align}
However, the AAA algorithm approximates the generalised Schwarz function as a function of $z\in\Omega$. Hence, we wish to calculate the corresponding pole and residue of $S_{\partial\Omega}(z)$. If $z=\varphi(w)$, we can write 
\begin{align}
    z=\varphi(\xi_0)+\varphi'(\xi_0)(w-\xi_0)+O((w-\xi_0)^2),
\end{align} 
for $w$ near $\xi_0$. Close to the pole, we have
\begin{align}
    S_{\partial\Omega}(w)\sim \frac{\Xi}{w-\xi_0}, \quad w\in\mathbb{D}\implies S_{\partial\Omega}(z)\sim\frac{\Xi\varphi'(\xi_0)}{z-\varphi(\xi_0)},\quad z\in\Omega.
\end{align}
This shows that the pole and residue produced by the AAA algorithm should be $\varphi(\xi_0)$ and $\Xi\varphi'(\xi_0)$ respectively. Indeed, for $C=1$, $a=3$ and $\xi_0=0.99$, we expect, to 4 decimal places, a pole at $3.6533$ with a residue of $2.9174\times 10^2$. Besides a small imaginary part $O(10^{-10})$ added to the residue, this is what the code produces. The AAA algorithm has recreated the pole and residue of this WQD to a sufficient accuracy. 

\begin{figure}
    \centering
    \subfloat[]{\includegraphics[width=0.46\textwidth]{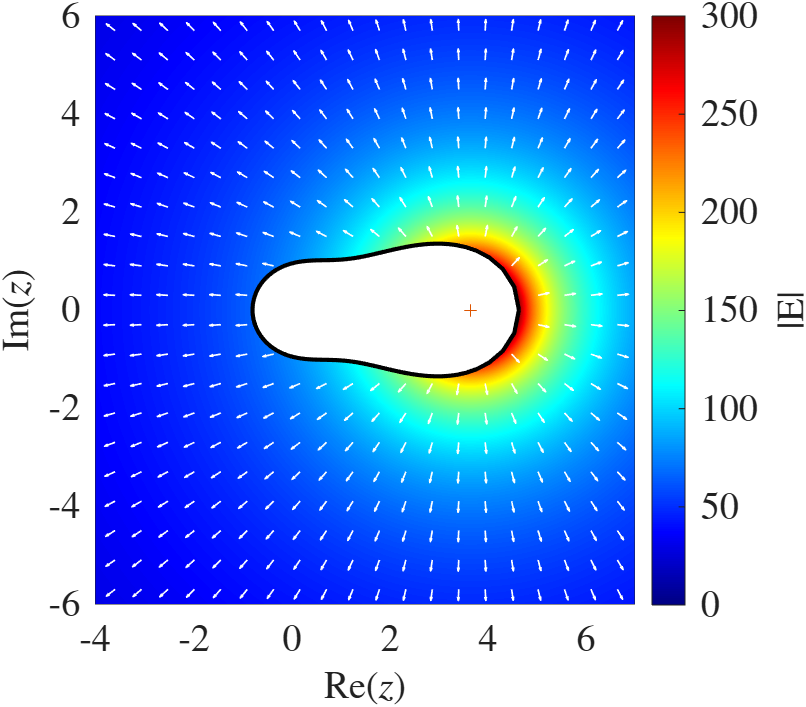}\label{fig:WQDwCB1}}%
    \hfill
    \subfloat[]{\includegraphics[width=0.46\textwidth]{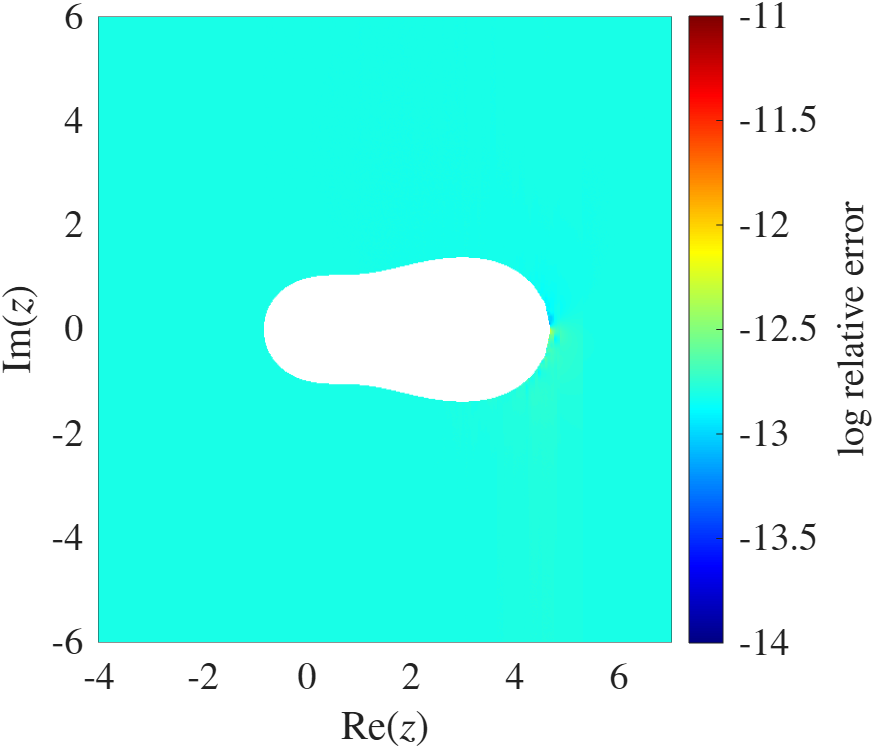}\label{fig:WQDwCB3}}
    \caption{(a) The electric field produced by the weighted quadrature domain with boundary given by~\eqref{PQD} and charge distribution $\rho^*(z)=|z|^4$ supported on its interior, computed using Algorithm 1. (b) The logarithmic relative error between the field computed by Algorithm 1 and the field produced by AQ.}
    \label{fig:WQDs}
\end{figure}

We demonstrate our approach for the weighted quadrature domain in Figure~\ref{fig:WQDs}. In Figure \ref{fig:WQDwCB1} we generate the electric field due to the single pole and residue output by the AAA algorithm with the appropriate $\overline{\partial}-$antiderivative and boundary. The log difference is shown in Figure \ref{fig:WQDwCB3}. The cubature rule is inaccurate immediately adjacent to the boundary, so these pixels have been masked. The maximum error in the electric field, excluding a layer of width about $0.02$ around $\Omega$ to disregard boundary effects, is about $1.8\times10^{-12}$.

The figure demonstrates that the electric field due to this WQD with the charge distribution $\rho^*(z)=|z|^4$ is equivalent to the electric field due to a point charge. An observer exterior to this domain who could only measure electric fields would not be able to tell the difference between; (i) this domain with this weighting applied to it, (ii) a point charge at $\varphi(\xi_0)$ with residue $\Xi\varphi'(\xi_0)$, or (iii) a disc centred at $\varphi(\xi_0)$ with any radially symmetric weight that integrates to $\Xi\varphi'(\xi_0)$, provided the observer was also exterior to this disc. We have thus provided another distinct shape that is electrically equivalent to a point charge.

\subsection{Continuous Densities} \label{sec:neumannoval}
So far, we have placed limited restrictions on the charge distribution $\rho^*$. Although, physically, $\rho^*$ is real-valued; for what follows, we allow $\rho^*\in C(\overline{\Omega})$, the space of continuous complex valued functions on $\overline{\Omega}$, for mathematical generality. Identifying $\mathbb{C}$ with $\mathbb{R}^2$, the Stone-Weierstrass theorem \cite{stone1948a,Stone1948b} implies that the polynomials in $z$ and $\overline{z}$, i.e.\ linear combinations of monomials of the form $z^n\,\overline{z}^m$, are dense in $C(\overline{\Omega})$. This provides a convenient basis for our study of $\partial_w-$antiderivatives. Consider the function
\begin{align}\label{generaldensity}
    \rho(z,w)=\sum_{n,\, m\geq 0}a_{nm}\,z^n\, w^m ,
\end{align}
for some collection $\{a_{nm}\}\in\mathbb{C}$.  We see from \eqref{generaldensity} that $\rho$ has a $\partial_w-$antiderivative of the form
\begin{align}\label{genantideriv}
    S(z,w)=\sum_{n,m\geq 0}\frac{a_{nm}}{m+1}\,z^n\,w^{m+1}+H(z),
\end{align}
for any analytic function $H$. 
\begin{figure}
    \centering
    \subfloat[$S^*(z)=\overline{z},\ \rho^*(z)=1$]{\includegraphics[width=0.46\textwidth]{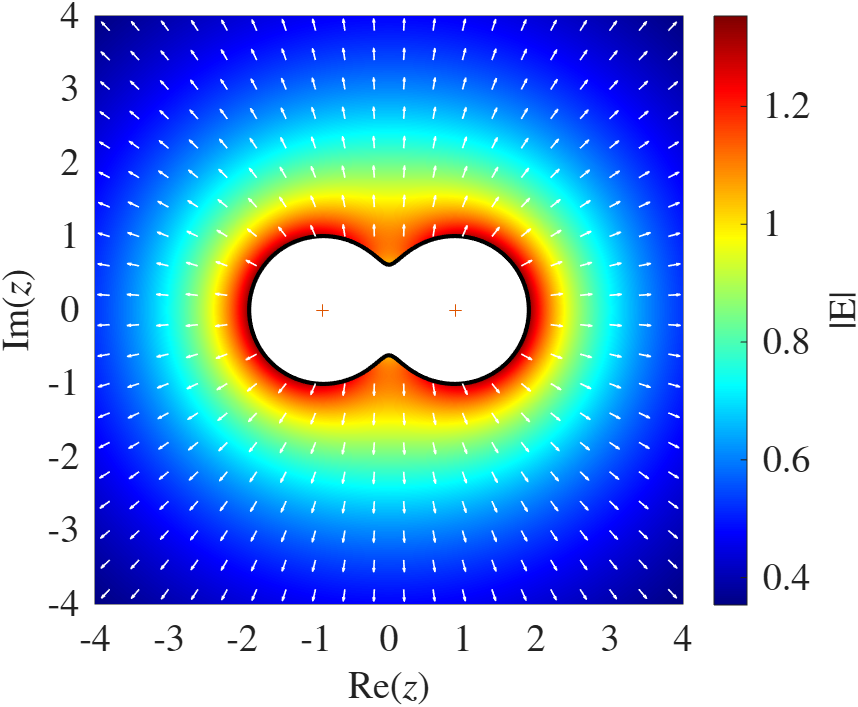}\label{fig:oval4}}%
    \hfill
    \subfloat[$S^*(z)=|z|^2,\ \rho^*(z)=z$]{\includegraphics[width=0.46\textwidth]{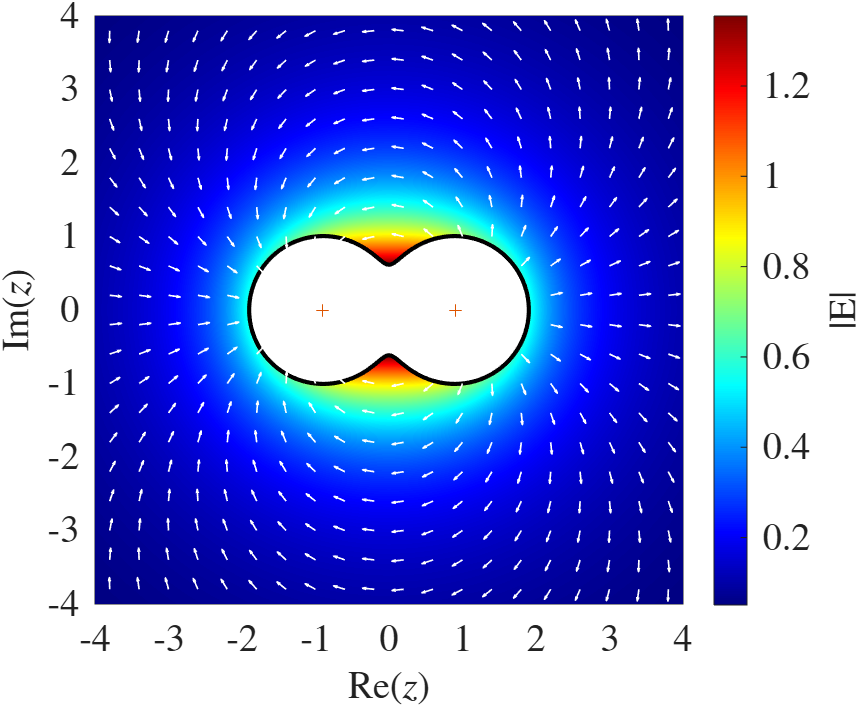}\label{fig:oval2}}\\[0.5em]
    \subfloat[$S^*(z)=\overline{z}^2,\ \rho^*(z)=2\overline{z}$]{\includegraphics[width=0.46\textwidth]{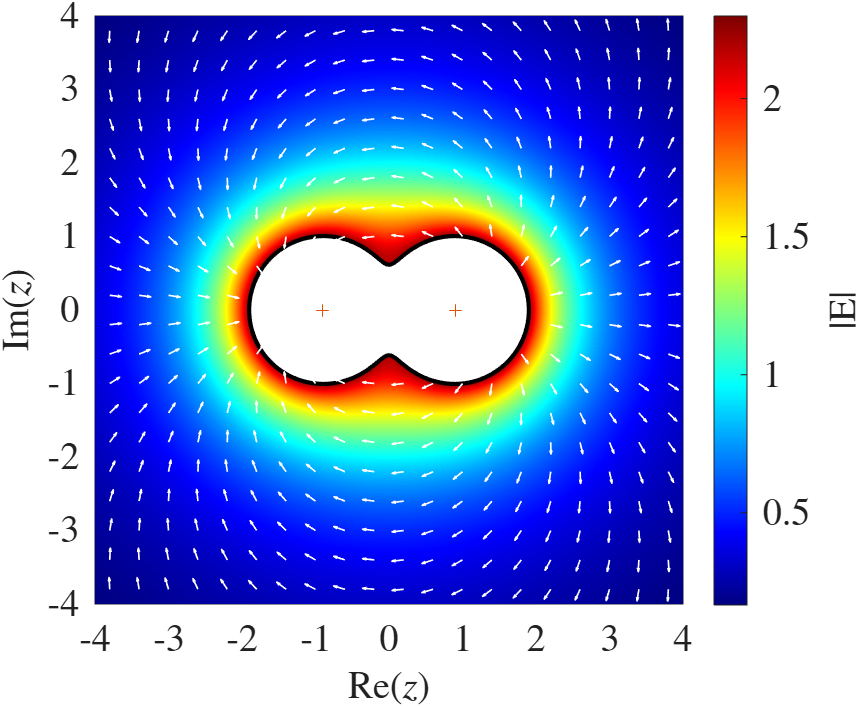}\label{fig:oval3}}%
    \hfill
    \subfloat[$S^*(z)=\overline{z}|z|^2,\ \rho^*(z)=2|z|^2$]{\includegraphics[width=0.46\textwidth]{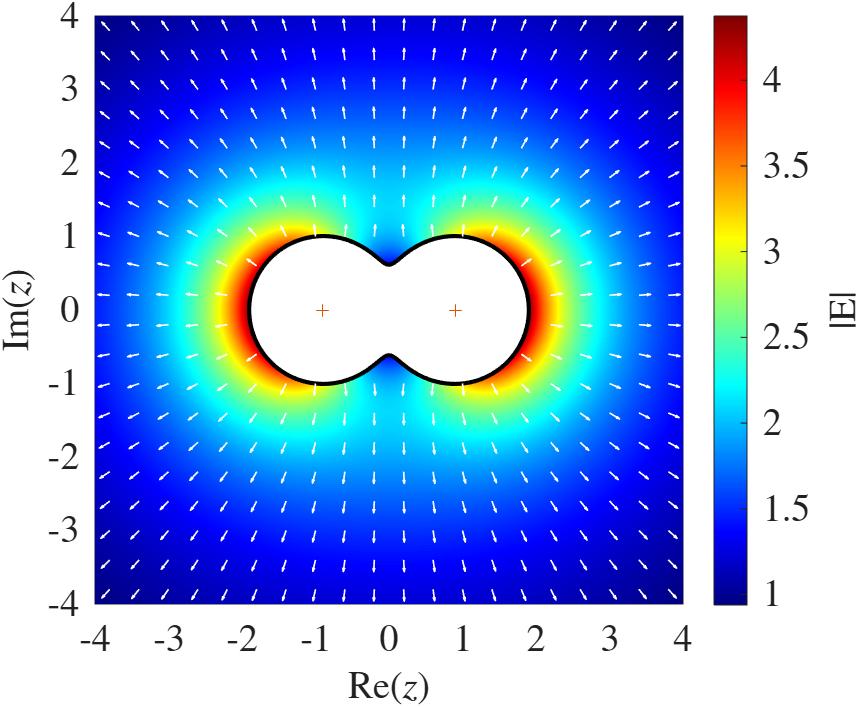}\label{fig:oval1}}
    \caption{The electric fields calculated by \eqref{maineq} due to four different charge distributions supported on the Neumann oval. Note the varying colour scales.}
    \label{fig:ovals}
\end{figure}
Since this function lacks poles, it is not of interest when considering \eqref{maineq}; we henceforth drop it for brevity. For a generalised Schwarz function, by linearity,
\begin{subequations}
\begin{equation}
S_{\partial\Omega}(z) = \sum_{n,m\geq 0}\frac{a_{nm}}{m+1}S_{nm}(z),
\end{equation}
where
\begin{equation}
S_{nm}(z)\dot{=}z^n\,\overline{z}^{m+1}.
\end{equation}
\end{subequations}

Determining the $S_{nm}$ functions, which we name the \say{generalised Schwarz basis functions}, on a domain $\Omega$ allows for the determination of the electric field for any continuous charge distribution by way of \eqref{maineq}. Since the Schwarz function $S_0(z)\dot{=}\overline{z}$ exists uniquely, the uniqueness of these generalised Schwarz basis functions follows by composition. In Figure \ref{fig:ovals}, we provide examples of electric fields due to charge distributions given by monomials supported on the Neumann oval, which is an unweighted quadrature domain with two nodes \cite{Shapiro_1992}. The $\overline{\partial}-$antiderivative used to generate the image using Algorithm 1 is also specified. Note that the generalised Schwarz functions considered in Figures \ref{fig:oval2} and \ref{fig:oval3} induce non-real charge distributions. Since $\rho^*$ is not real, the \say{electric field} is given by 
\begin{equation}\label{complexEfield}
    \overline{E_{\rho^*}(w)}=\int_{\Omega} \frac{\overline{\rho^*}(\xi)}{w-\xi}dA(\xi),
\end{equation}
and not by~\eqref{realEfield}.

\begin{figure}
    \centering
    \subfloat[]{\includegraphics[width=0.4\textwidth]{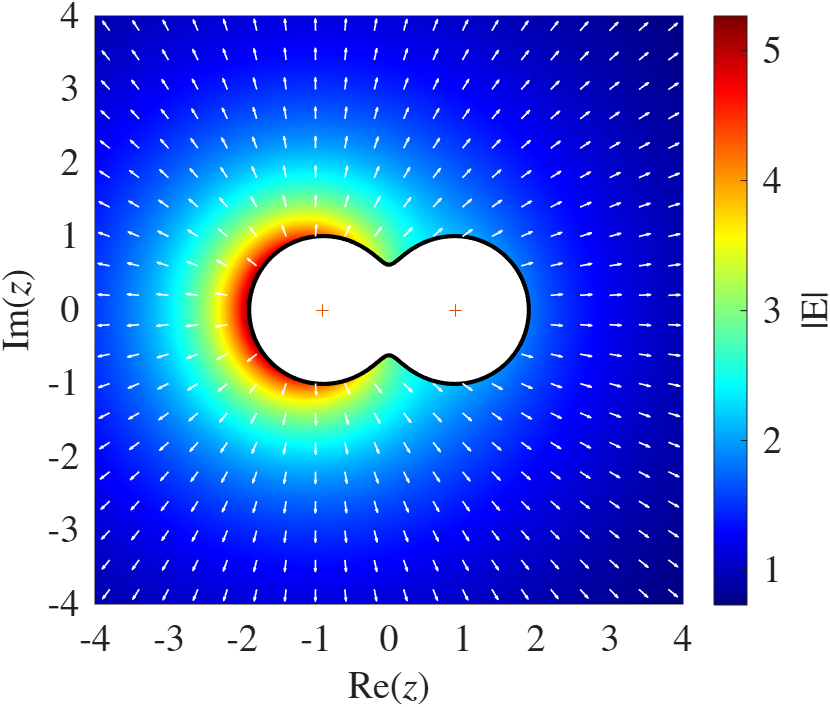}\label{fig:recon_a}}%
    \hfill
    \subfloat[]{\includegraphics[width=0.4\textwidth]{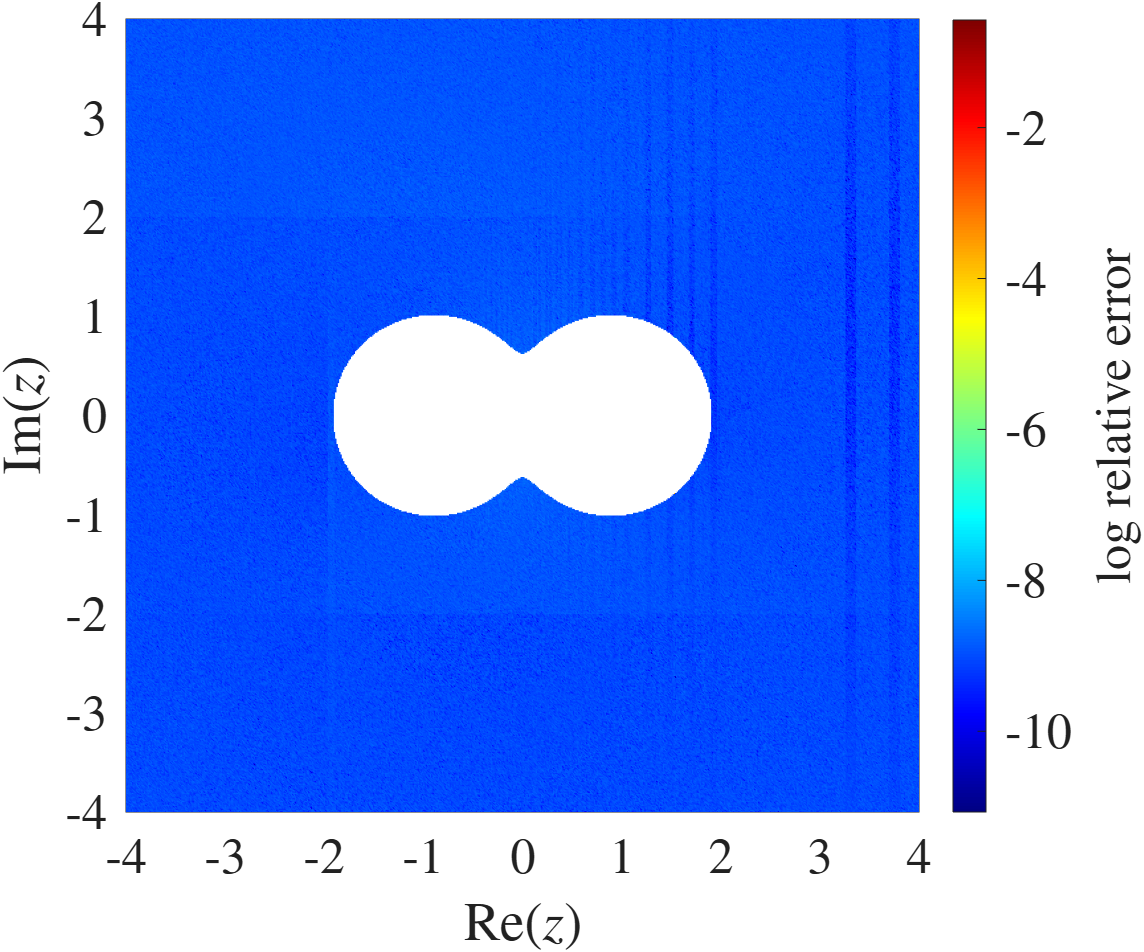}\label{fig:recon_b}}
    \caption{The electric field due to the charge distribution \eqref{chargedistribution} supported on the Neumann oval. (a) The field computed using Algorithm 1. (b) The logarithmic relative error in the field produced by Algorithm 1, compared with the field produced by AQ.}
    \label{fig:reconstruction}
\end{figure}

Even when $\rho^*$ is real-valued, its expansion~\eqref{generaldensity} may contain complex monomials. For example, consider the square of the absolute value function translated, which is a combination of the basis elements considered in Figure \ref{fig:ovals}:
\begin{subequations}
\begin{align}
\rho^*(z)&=|z-1|^2=1-z-\overline{z}+|z|^2, \label{chargedistribution} \\
    S^*(z)&=\overline{z}-|z|^2-\frac{1}{2}\overline{z}^2+\frac{1}{2}\overline{z}|z|^2,
\end{align}
\end{subequations}
where $S^*$ is the $\overline{\partial}-$antiderivative of $\rho^*$. Collecting the poles and scaling the residues with the appropriate coefficients, we obtain Figure \ref{fig:reconstruction} as our approximation of the electric field due to the charge distribution given in \eqref{chargedistribution}. Although the figure appears to show two poles, each is in fact a cluster of nearby simple poles whose residues are of order $10^7$ but nearly cancel, so that the sum of the residues in each cluster is of order one.

The error incurred in the fields by approximating a continuous density $\lambda$ by $\rho^*$
can be quantified using the potential
\begin{align}
    U_{\Omega}(w):=\int_{\Omega}\frac{dA(\xi)}{|w-\xi|}, \qquad w\in\mathbb{C},
\end{align}
which is the modulus analogue of the Cauchy transform of $\Omega$. If the true and approximated density, $\lambda$ and $\rho^*$, generate the fields $\mathcal{F}_{\lambda}$ and $\mathcal{F}_{\rho^*}$, respectively, then for
$w\in\mathbb{C}\setminus\overline{\Omega}$,
\begin{align}
    |\mathcal{F}_{\lambda}(w)-\mathcal{F}_{\rho^*}(w)|
    =\left|\int_{\Omega}\frac{\lambda(\xi)-\rho^*(\xi)}{\xi-w}\,dA(\xi)\right|
    \leq U_{\Omega}(w)\,\|\lambda-\rho^*\|_\infty .
\end{align}
The function $U_{\Omega}$ is continuous on $\mathbb{C}$, subharmonic on $\mathbb{C}\setminus\overline{\Omega}$ and vanishes at infinity, so by the maximum principle for subharmonic functions~\cite{ransford1995potential} its supremum over $\mathbb{C}\setminus\overline{\Omega}$ is attained on $\partial\Omega$. Hence
\begin{align}
    |\mathcal{F}_{\lambda}(w)-\mathcal{F}_{\rho^*}(w)|
    \leq \max_{\zeta\in\partial\Omega}U_{\Omega}(\zeta)\,\|\lambda-\rho^*\|_\infty ,
\end{align}
and, by \eqref{bound} and the triangle inequality, the absolute error between the field
and its approximant $\tilde{\mathcal{F}}$ is bounded by
\begin{align}
    |\mathcal{F}_{\lambda}-\tilde{\mathcal{F}}|(w)
    \leq \frac{\varepsilon|\partial\Omega|}{2\,d(w)}
    + \max_{\zeta\in\partial\Omega}U_{\Omega}(\zeta)\,\|\lambda-\rho^*\|_\infty .
\end{align}

\subsection{Ellipses}
\label{sec:ellipse}
The poles of the generalised Schwarz function often exhibit a distinct structure, for example, in the delineation of a branch cut. The shapes formed by these poles have been identified with the mother body of $\Omega$ in \cite{zavalani2026cubaturerationalapproximation}, where this is demonstrated for the ellipse with $S^*(z)=\overline{z}$. In this section, we show that the same structure holds for non-trivial weightings, and how this can be used to compute the 2D electric field due to weighted ellipses.

\begin{figure}
    \centering
    \subfloat[]{\includegraphics[width=0.46\textwidth]{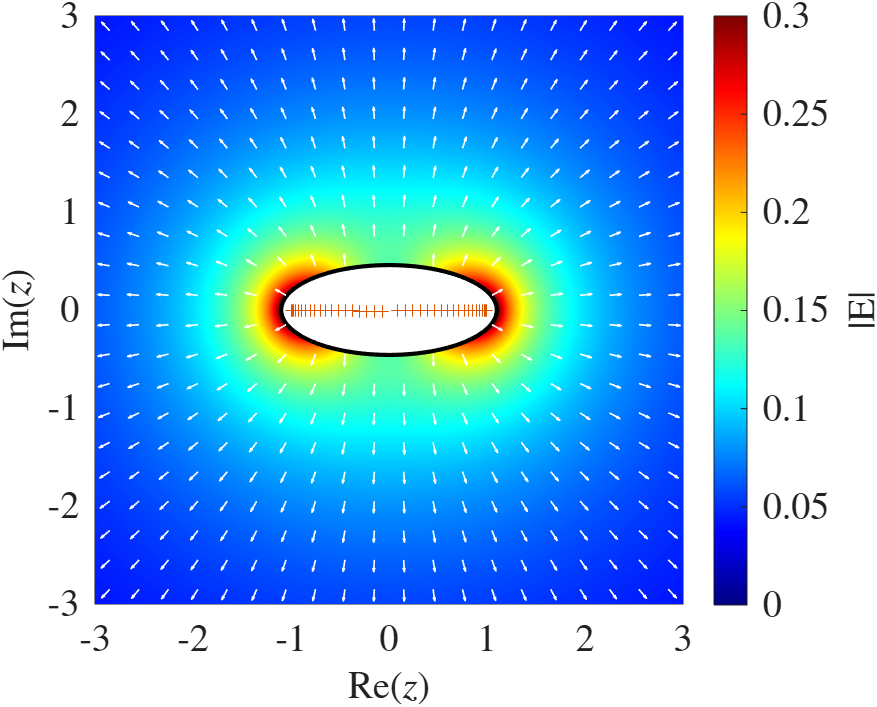}\label{fig:e21}}%
    \hfill
    \subfloat[]{\includegraphics[width=0.46\textwidth]{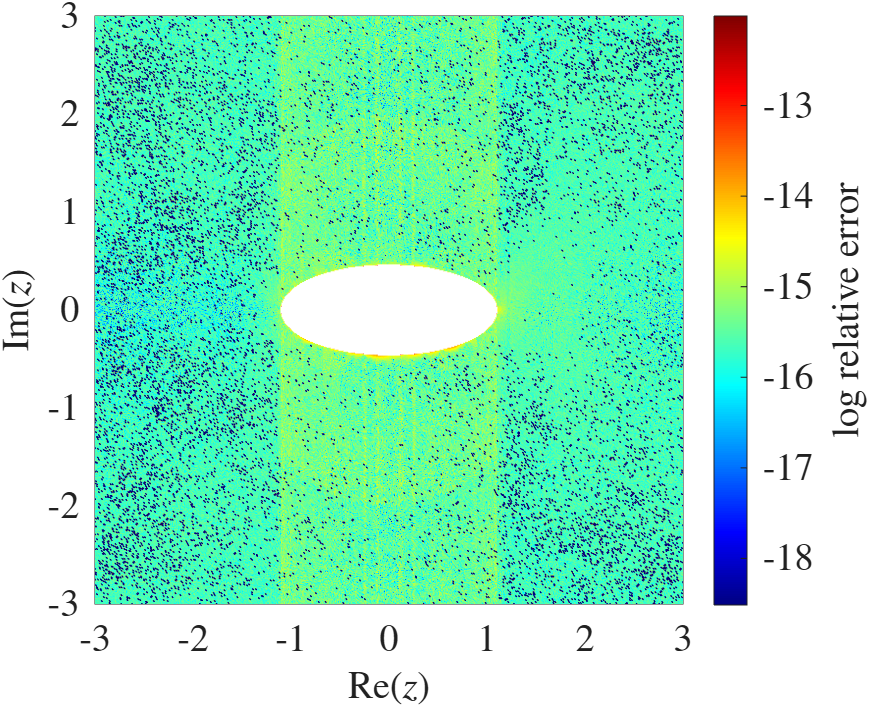}\label{fig:e22}}
    \caption{For an ellipse with focal length $c=1$ and semi-axis $a=1.1$, (a) shows the electric field due to the charge distribution $\rho^*(z)=|z|^2$, computed by Algorithm 1 with $38$ poles, while (b) shows the log relative error compared with the electric field calculated by AQ.}
    \label{fig:weightedellipses}
\end{figure}

Figure \ref{fig:e21} shows the electric field generated by Algorithm 1 due to a charge distribution $\rho^*(z)=|z|^2$ supported on an ellipse. Also displayed are the poles of the resulting generalised Schwarz function, given by the AAA algorithm's approximation of $S^*(z)=\frac{1}{2}\overline{z}^2z$. The poles lie in the interval $\left[-c,c\right]$, with clustering as the poles approach $\pm c$, where $c$ is the focal length of the ellipse. The adaptive quadrature rule (not shown in the figure) took $O(10^2)$ times as long as the cubature rule to compute on a laptop, for a $600\times600$ point grid. (In this example, we altered the tolerance to $1\times10^{-14}$, which decreased the error by around $4$ orders of magnitude.)

\begin{figure}
    \centering
    \subfloat[$\rho^*(z)=|z|^2$]{\includegraphics[width=0.48\linewidth]{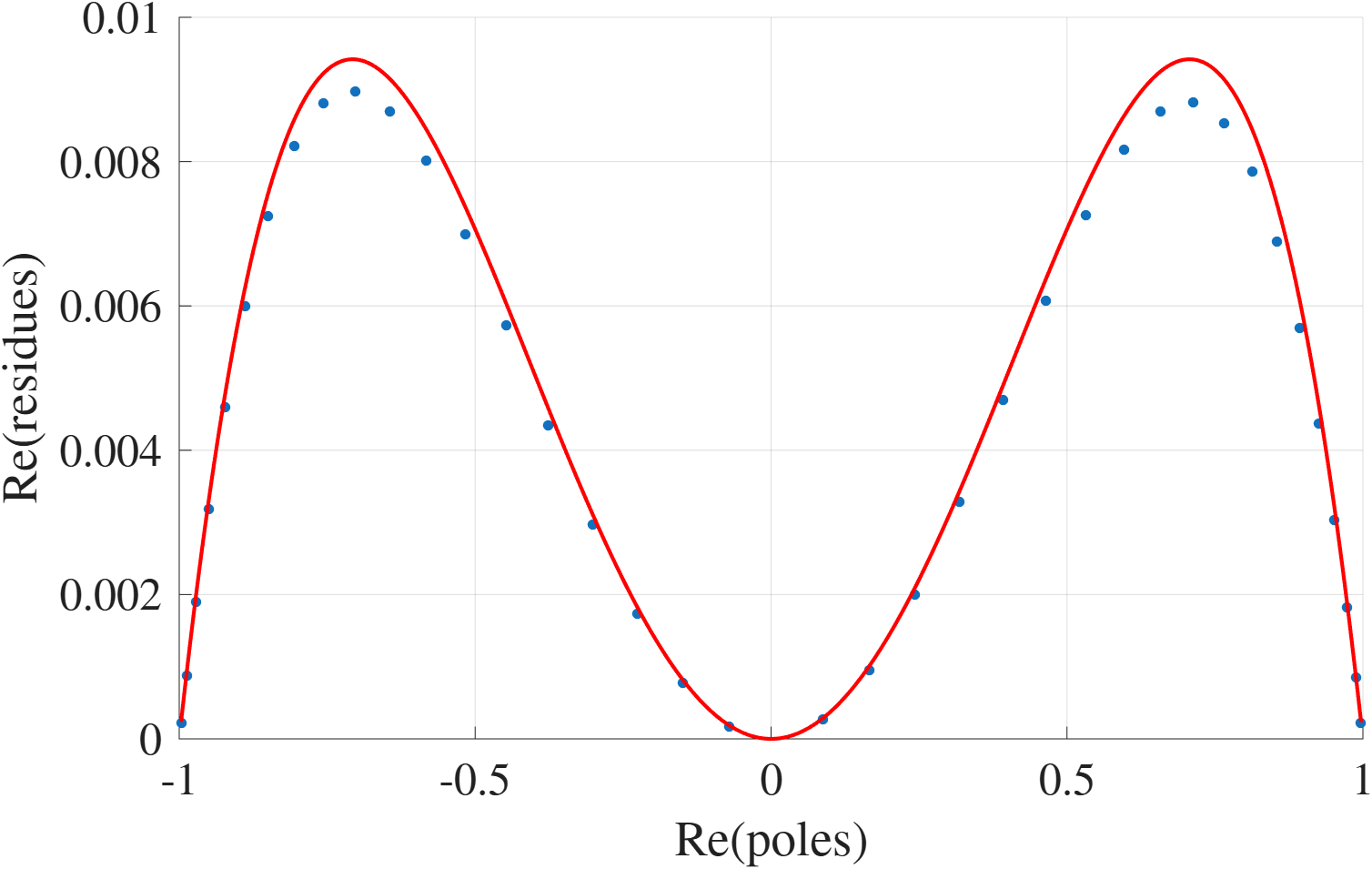}\label{fig:e23a}}%
    \hfill
    \subfloat[$\rho^*(z)=\exp(|z|^2)$]{\includegraphics[width=0.48\linewidth]{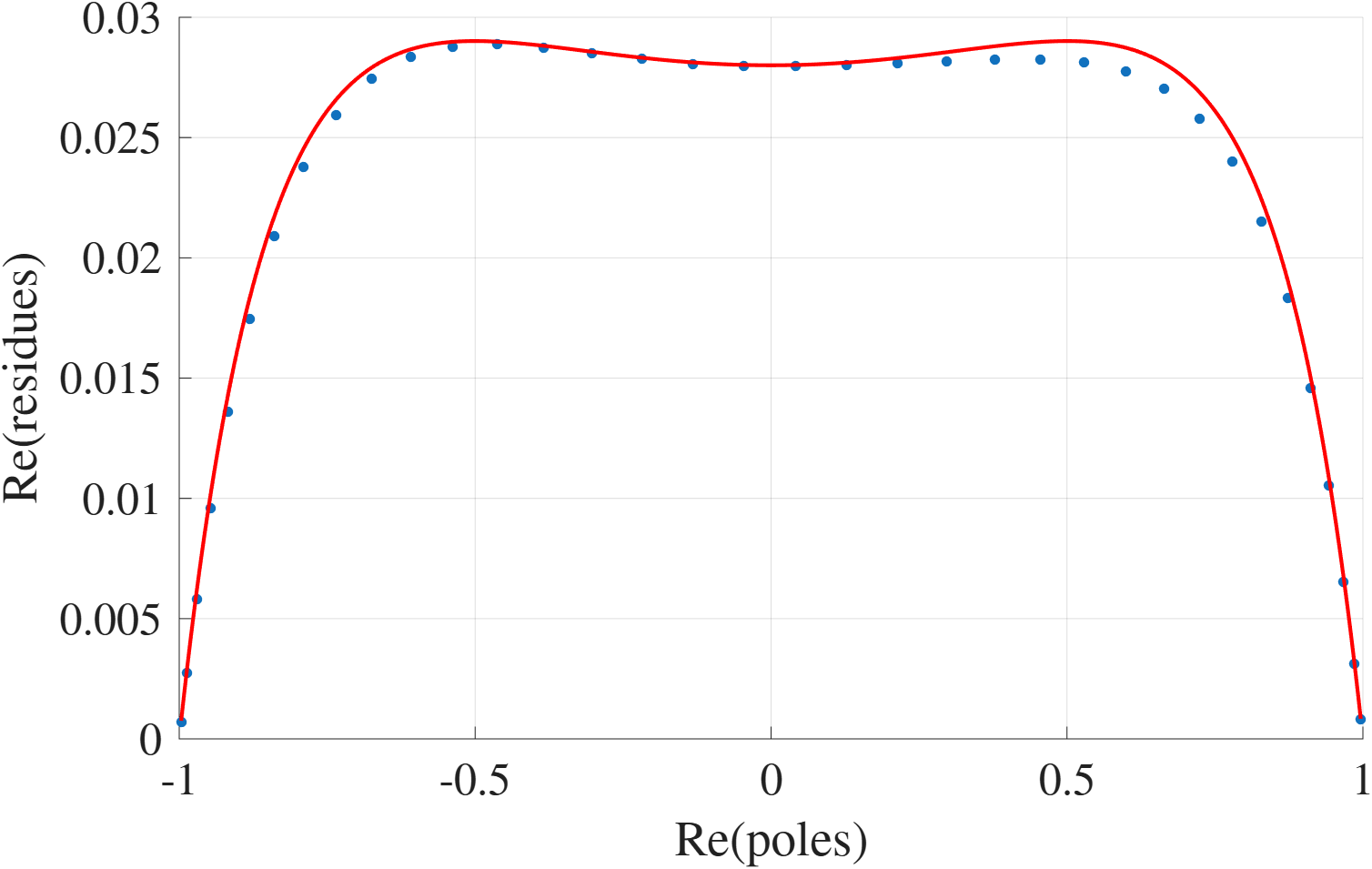}\label{fig:e23b}}
    \caption{The poles and residues for two different approximate generalised Schwarz functions for the ellipse with focal length $c = 1$ and semi-axis $a = 1.1$, generated by the AAA algorithm. The real parts of the residues are plotted against the real parts of the poles in blue, with the approximated function \eqref{residueapprox} in red.}
    \label{fig:e23}
\end{figure}

The AAA algorithm is well known to delineate branch cuts in this way \cite{horning2025quadratureformulasrationalapproximations}. This behaviour is explained by the potential theory of rational approximation: for Padé approximants to functions with branch points, \cite{stahl1997convergence} showed that the poles accumulate on a contour of minimal capacity and that, asymptotically, they are distributed according to its equilibrium measure. What is perhaps less well-studied is the reasoning behind the distribution of residues observed. Let $a,b$ denote the semi-axes of an ellipse, with focal length $c$, so $c^2=a^2-b^2$. It is known \cite{Shapiro_1992} that the Schwarz function $S_0$ for the ellipse takes the form
\begin{subequations}
\begin{align}
    S_0(z)&=\alpha z-\beta\sqrt{z^2-c^2},
\end{align}
where the parameters $\alpha$ and $\beta$ are given by
\begin{align}
    \alpha := \frac{a^2+b^2}{c^2}, \qquad \beta:=\frac{2ab}{c^2}.
\end{align}
\end{subequations}
Now, consider the ellipse with a continuous weighting $\rho^*$ of the form given by \eqref{generaldensity} (with $w = \overline{z}$), which has $\overline{\partial}$-antiderivative \eqref{genantideriv}. Substituting $S_0$ for $\overline{z}$, we see that the generalised Schwarz function is given by
\begin{align}
    S_{\partial\Omega}(z)&=\sum_{n,m\geq 0}\frac{a_{nm}}{m+1}z^n\left(\alpha z-\beta\sqrt{z^2-c^2}\right)^{m+1}.
\end{align}
From this we have shown that the generalised Schwarz function maintains the branch points of the Schwarz function, at $\pm c$. The simplest choice of branch cut would then be $\left[-c,c\right]$, which Figure \ref{fig:weightedellipses} indicates has been chosen by the AAA algorithm. To identify the residues, we use the Cauchy integral representation \cite{EstradaKanwal2000} to write $S_{\partial\Omega}$ as
\begin{equation}
    S_{\partial\Omega}(z) = H(z) + \frac{1}{2\pi i}\int_{-c}^{c} \frac{J(t)}{t-z}\,\mathrm{d}t,
\end{equation}
where $H$ is analytic in a neighbourhood of the domain $\Omega$ and $J$ is the jump
of $S_{\partial\Omega}$ across the branch cut,
\begin{equation}
    J(t) := S_{\partial\Omega}^{+}(t) - S_{\partial\Omega}^{-}(t), \qquad t \in (-c,c).
\end{equation}
Here $S_{\partial\Omega}^{\pm}(t) := \lim_{\varepsilon\to 0^{+}} S_{\partial\Omega}(t \pm i\varepsilon)$
denote the boundary values from above and below the cut. We see that by discretising the integral by a string of poles $p_k$ along the branch cut determined by the AAA algorithm, we can write the non-analytic part $S_{\partial\Omega}^{NA}$ as
\begin{align}
    S_{\partial\Omega}^{NA}(z)\approx \frac{1}{2\pi i}\sum_{p_k\in\left[-c,c\right]}\frac{J(p_k)}{p_k-z}\Delta p_k,
\end{align}
where $\Delta p_k$ denotes the local spacing; it can be approximated as $\Delta p_k\approx 1/\bigl(N\lambda(p_k)\bigr)$, where $\lambda$ is the density of the poles and $N$ is the number of poles. We can approximate the distribution of the poles by the arcsine distribution,
\begin{align}\label{arcsinedist}
    \lambda(x)=\frac{1}{\pi\sqrt{c^2-x^2}},
\end{align}
which is the equilibrium measure of the segment $\left[-c,c\right]$ \cite{saff1997logarithmic}. The residue associated with $p_k$ is thus
\begin{align}
    c_k \sim -\frac{1}{2\pi i}J(p_k)\Delta p_k=-\frac{1}{2Ni}J(p_k)\sqrt{c^2-p_k^2}.
\end{align}
Above and below the branch cut, the Schwarz function $S_0$ will take the form
\begin{align}
    S_0(z)=\alpha z \mp i\beta \sqrt{c^2-z^2},
\end{align}
so,  $J(p_k)$ can be evaluated as
\begin{align}
\begin{aligned}
        J(p_k)&=S\Big(p_k,\alpha p_k - i\beta \sqrt{c^2-p_k^2}\Big)-S\Big(p_k,\alpha p_k + i\beta \sqrt{c^2-p_k^2}\Big)\\
    &=\sum_{n,m\geq0}\frac{a_{nm}}{m+1}p_k^n\Big(\Big(\alpha p_k - i\beta \sqrt{c^2-p_k^2}\Big)^{m+1}-\Big(\alpha p_k + i\beta \sqrt{c^2-p_k^2}\Big)^{m+1}\Big)\\
    &=-i\beta\sqrt{c^2-p_k^2}\ \int_{-1}^1\rho\Big(p_k,\alpha p_k+ is\beta \sqrt{c^2-p_k^2}\Big)\ ds.
\end{aligned}
\end{align}
Then, the residues can be written in full as
\begin{align}\label{residueapprox}
    c_k \sim \frac{ab(c^2-p_k^2)}{Nc^2}\int_{-1}^1\rho\Big(p_k,\frac{a^2+b^2}{c^2} p_k+ is\frac{2ab}{c^2} \sqrt{c^2-p_k^2}\Big)\ ds.
\end{align}

Figure \ref{fig:e23} shows that the residues given by the AAA algorithm follow this trend well, diverging slightly from the prediction around the maxima; the poles generated by the AAA algorithm lie slightly above and below the branch cut $\left[-c,c\right]$, so some disagreement is expected. (Figure \ref{fig:e23b} is generated using the recently developed continuum AAA algorithm \cite{aaaratapproxcont}, since we found that this variant performed better for charge densities involving higher powers of $\overline{z}$.) 
This confirms the appropriateness of the cubature rule for an ellipse with a non-uniform charge density.

In fact, we can dispense with the AAA algorithm and approximate the electric field by
\begin{equation}
\overline{E(w)}=
\pi\sum_{k=1}^n \frac{c_k}{w-p_k},
\end{equation}
for $n$ poles $\{p_k\}$, with residues $\{c_k\}$ given by \eqref{residueapprox}, which are distributed according to \eqref{arcsinedist}. For $\rho^*(z)=\exp(|z|^2)$ and $n=50$ poles, we obtain a maximum field error of $\sim 10^{-15}$ using this approach compared with AQ. This matches the error produced by Algorithm 1.

\subsection{Domains with Cusps and Corners}\label{sec:cuspsandcorners}
The cubature rule does not require a smooth boundary; in this section, we study examples that involve corners and cusps, where the boundary is not $C^1$.

\begin{figure}
    \centering
    \subfloat[]{\includegraphics[width=0.49\textwidth]{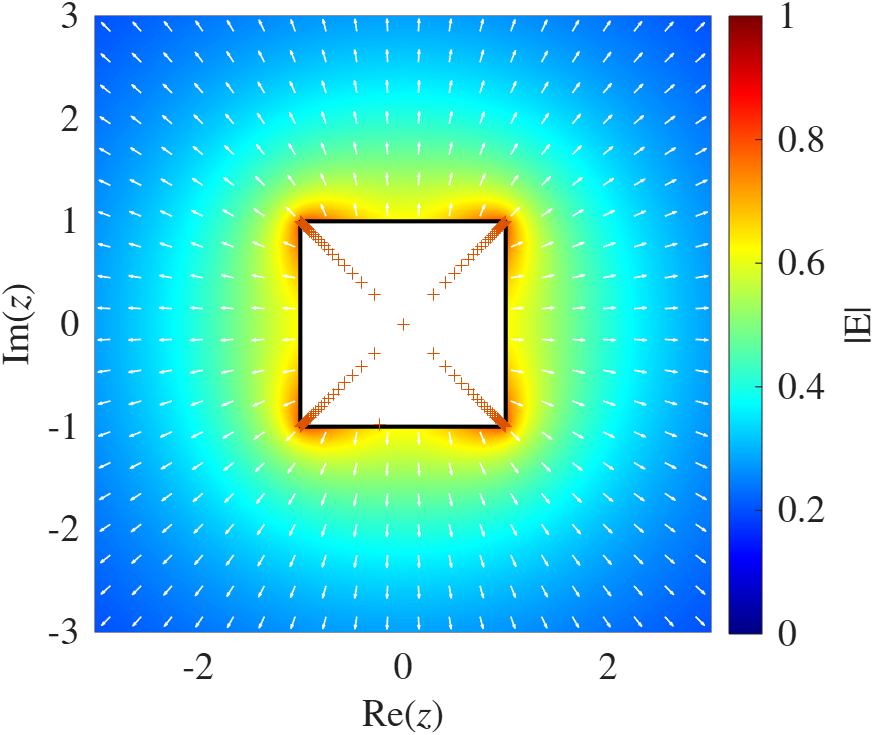}\label{fig:cardioid1}}%
    \hfill
    \subfloat[]{\includegraphics[width=0.49\textwidth]{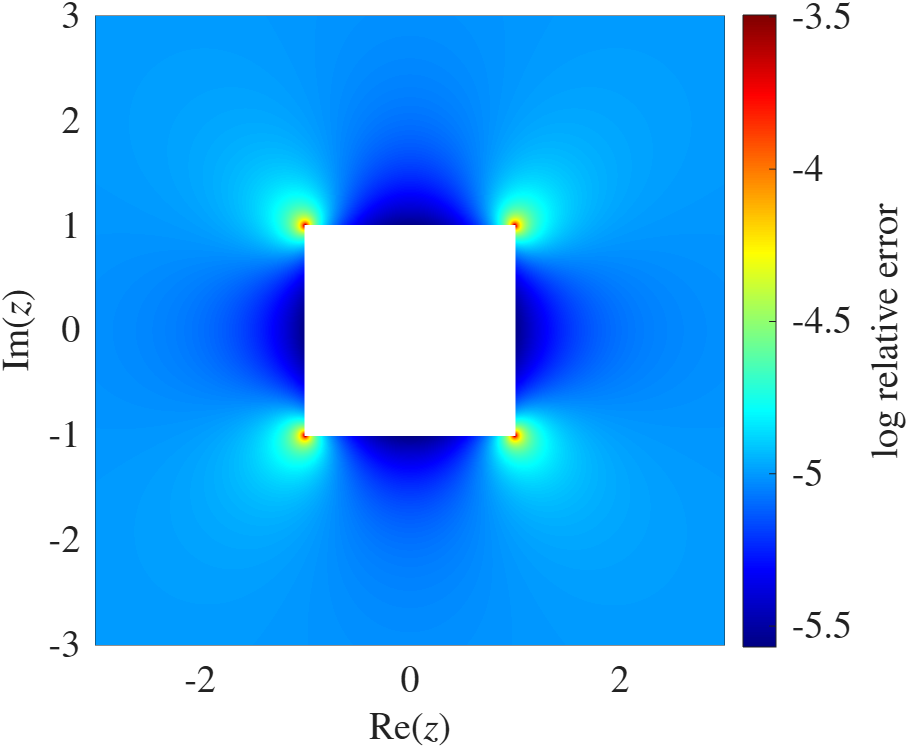}\label{fig:cardioid2}}
    \caption{(a) The electric field due to a charge distribution $\rho^*(z)=|z|^2$ supported on a $2\times2$ square centred at the origin, calculated using Algorithm 1 with $72$ poles. (b) The logarithmic relative error between this electric field and the electric field computed by AQ.}
    \label{fig:squares}
\end{figure}

\paragraph{Corners.}
The cubature formula was applied to uniformly charged squares in \cite{zavalani2026cubaturerationalapproximation}, and the AAA algorithm's root-exponential convergence in the presence of corner singularities \cite{gopal2019solving} was observed. Figure \ref{fig:squares} shows that choosing the non-uniform weighting $\rho^*(z)=|z|^2$, maintains the accuracy of the approximation in the evaluation of \eqref{maineq}, with a maximum relative error of about $0.02\%$, predictably occurring near the corners.

From the symmetry of the domain and the weighting we expect a pole at the origin. However, the AAA algorithm does not impose symmetry, and the most central pole appears at $(9.72-6.07i)\times10^{-3}$. Such symmetry breaking has been observed previously \cite{trefethen2020conformal}, and suggestions for imposing symmetry are given in \cite{nakatsukasa2026applications}.

\paragraph{Cusps.}
Rational approximations on domains with cusps have received comparatively less attention than domains with corners. We now look at an example of a shape with a cusp. 

The well-known Joukowsky airfoil~\cite{Joukowsky1910} is the bounded region $\Omega\subset\mathbb{C}$ enclosed by the curve $\partial\Omega=\varphi(\mathbb{T})$, where the mapping $\varphi:\mathbb{D}\rightarrow\mathbb{C}$ is given by
\begin{align}\label{jairfoil}
    \varphi(w)=a+rw+\frac{1}{a+rw}, \qquad w\in\mathbb{T},
\end{align}
for $r\in\mathbb{R}$ and $a\in\mathbb{C}$. That is, $\varphi$ is the Joukowsky map $\zeta\mapsto\zeta+1/\zeta$ applied to the circle $|\zeta-a|=r$, and serves only as a parametrisation of the boundary of the airfoil. The boundary has a cusp for particular choices of $a$ and $r$. We take $r=|a+1|$, so that the circle $|\zeta-a|=r$ passes through $\zeta=-1$, and leads to $\varphi'(-1)=0$. This places a cusp at $\varphi(w)=-2$.

\begin{figure}
    \centering
    \subfloat[]{\includegraphics[width=0.32\textwidth]{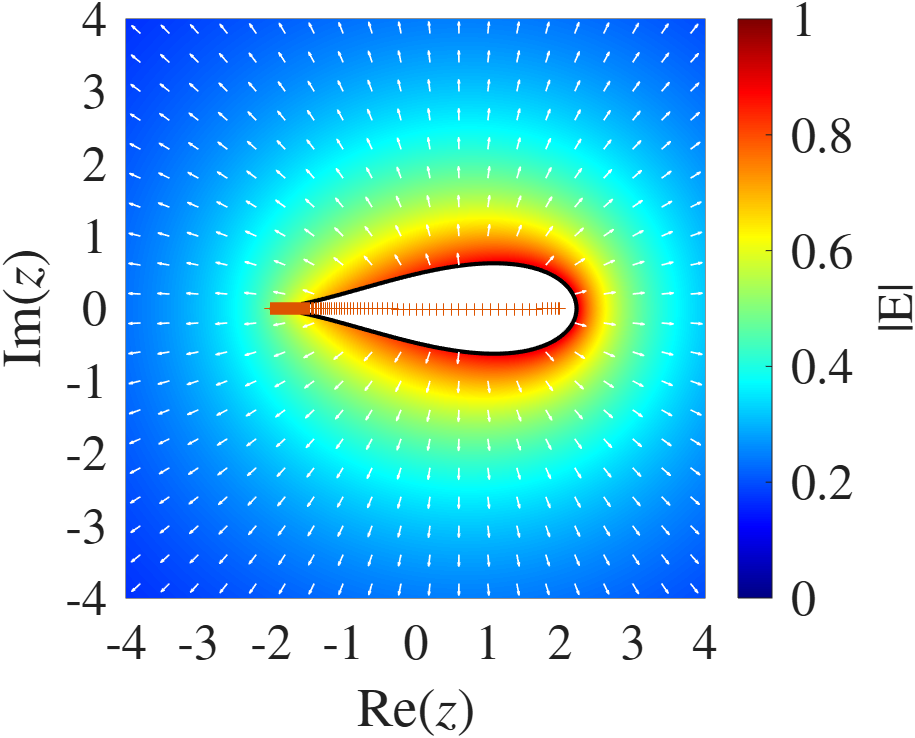}\label{fig:jkowun1}}%
    \hfill
    \subfloat[]{\includegraphics[width=0.32\textwidth]{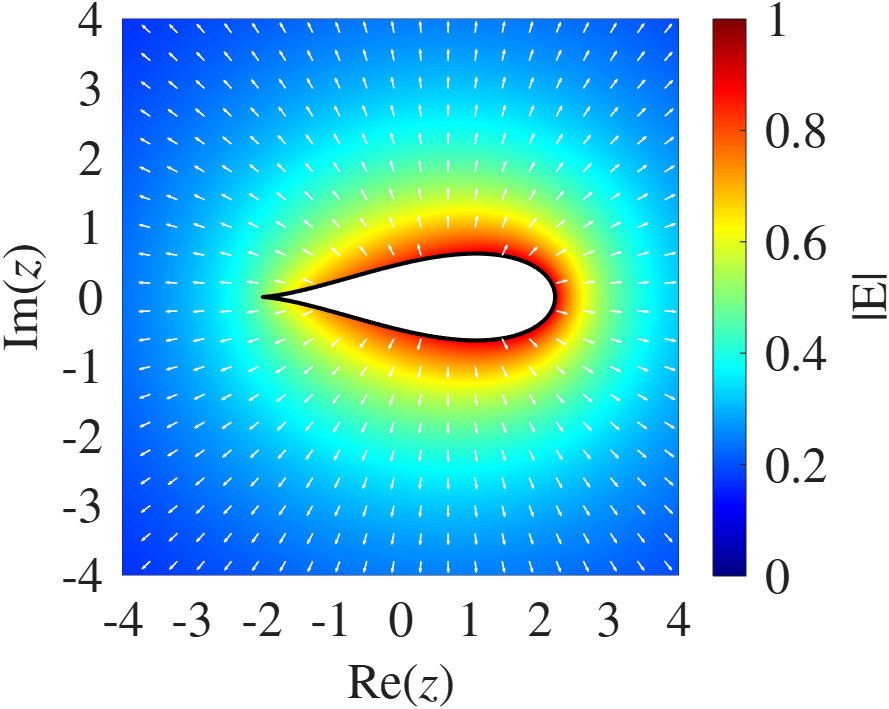}\label{fig:jkowun2}}%
    \hfill
    \subfloat[]{\includegraphics[width=0.32\textwidth]{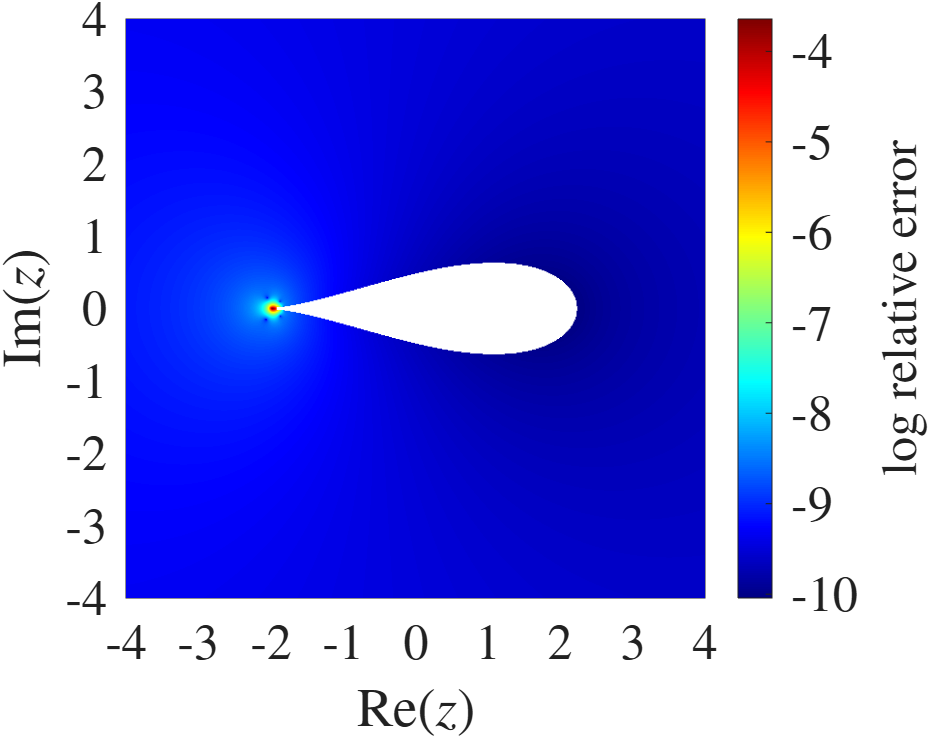}\label{fig:jkowun3}}
    \caption{The Joukowsky airfoil produced by \eqref{jairfoil} with parameters $a=0.3$, $r=1.3$. (a) The electric field due to a uniform charge distribution $\rho^*(z)=1$ computed using Algorithm 1 with $95$ poles, and (b) the same electric field computed by AQ. (c) The log of the relative error between the two methods.}
    \label{fig:jkow_unweighted}
\end{figure}

Figure \ref{fig:jkow_unweighted}(a) shows the electric field calculated using \eqref{maineq}, where we again see exponential clustering of the poles near the cusp, while \ref{fig:jkow_unweighted}(b) shows the electric field produced by AQ. The log difference shown in \ref{fig:jkow_unweighted}(c) demonstrates that, in this case, our construction reproduces the electric field with high accuracy, suffering the most at the cusp, where we see a maximum relative error of $\sim0.02\%$.

\begin{figure}
    \centering
    \subfloat[]{\includegraphics[width=0.32\textwidth]{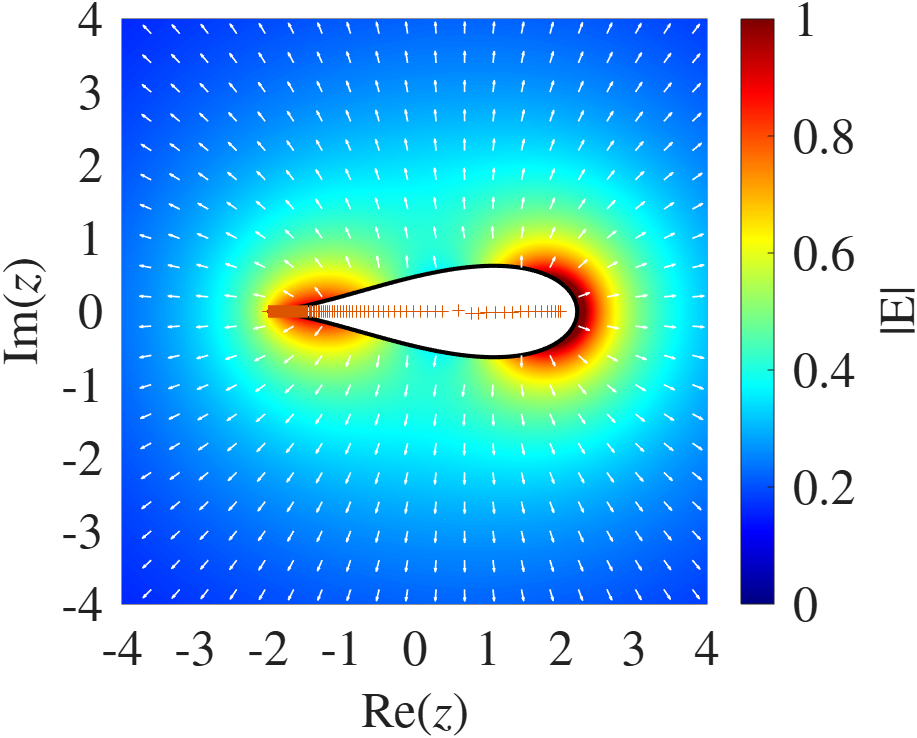}\label{fig:jkow1}}%
    \hfill
    \subfloat[]{\includegraphics[width=0.32\textwidth]{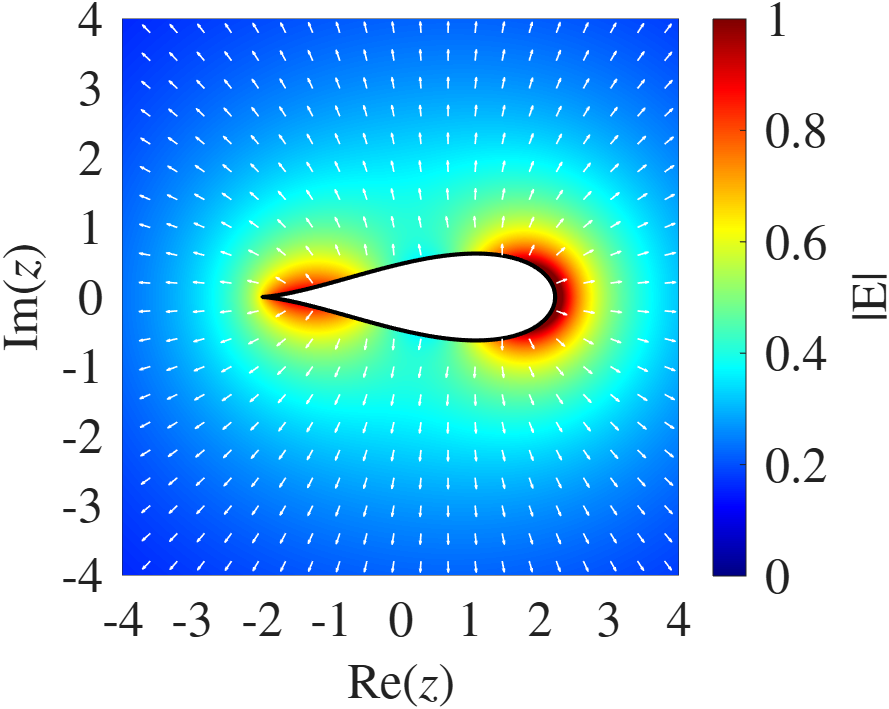}\label{fig:jkow2}}%
    \hfill
    \subfloat[]{\includegraphics[width=0.32\textwidth]{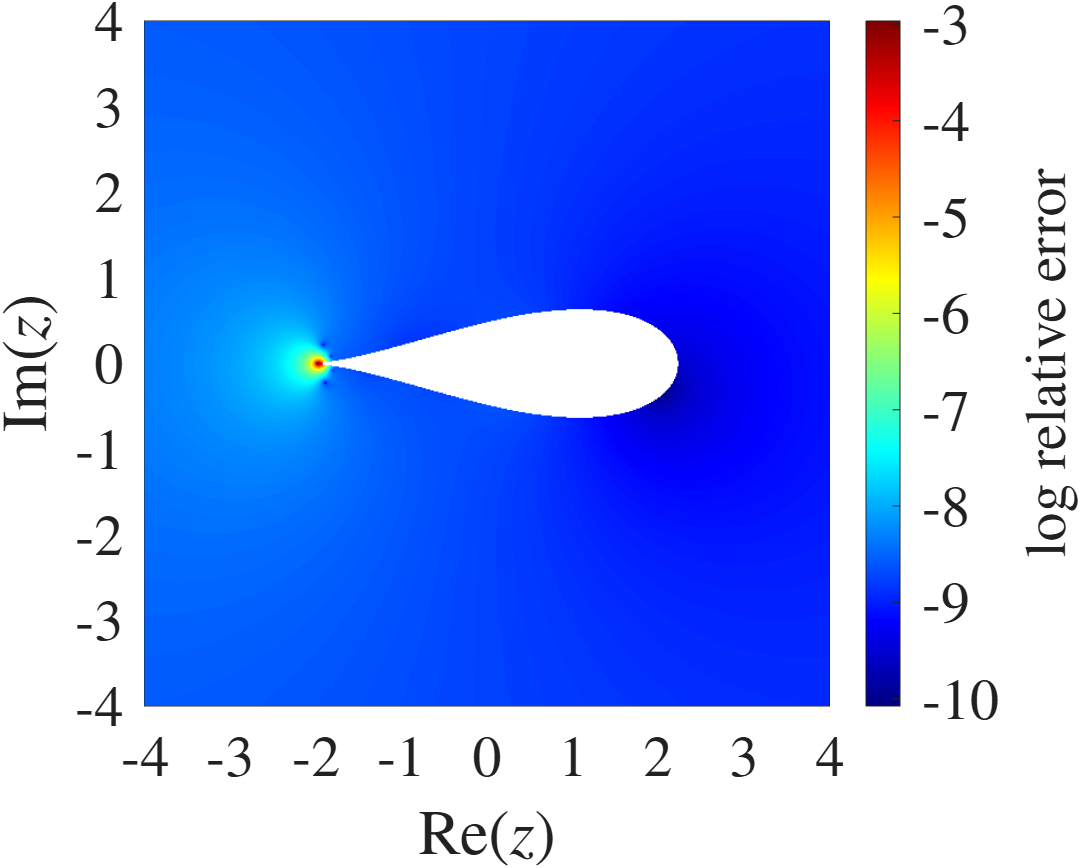}\label{fig:jkow3}}
    \caption{The Joukowsky airfoil produced by \eqref{jairfoil} with parameters $a=0.3$, $r=1.3$. (a) The electric field computed using Algorithm 1 due to the charge distribution \eqref{chargedist}, with $93$ poles, and (b) the same electric field computed by AQ. (c) The log of the relative error between the two methods.}
    \label{fig:jkow_all}
\end{figure}

We also consider a Joukowsky airfoil with the non-uniform charge distribution $\rho^*$ and the associated $\overline{\partial}-$antiderivative $S^*$ given by
\begin{align}\label{chargedist}
    \rho^*(z)=\left | z-\frac{1}{2}\right|^2,\qquad S^*(z)=\frac{1}{2}{\left(\overline{z}-\frac{1}{2}\right)}\left | z-\frac{1}{2}\right|^2.
\end{align}
Figure \ref{fig:jkow_all} shows the resulting electric field for the default AAA algorithm parameters, with (a) obtained from Algorithm 1, (b) from AQ and (c) showing the log relative difference. The error in the field is similar to that in the unweighted case. 

\subsection{Residue Calculations}\label{sec:residuecalcs}
\begin{figure}
    \centering
    \includegraphics[width=0.5\linewidth]{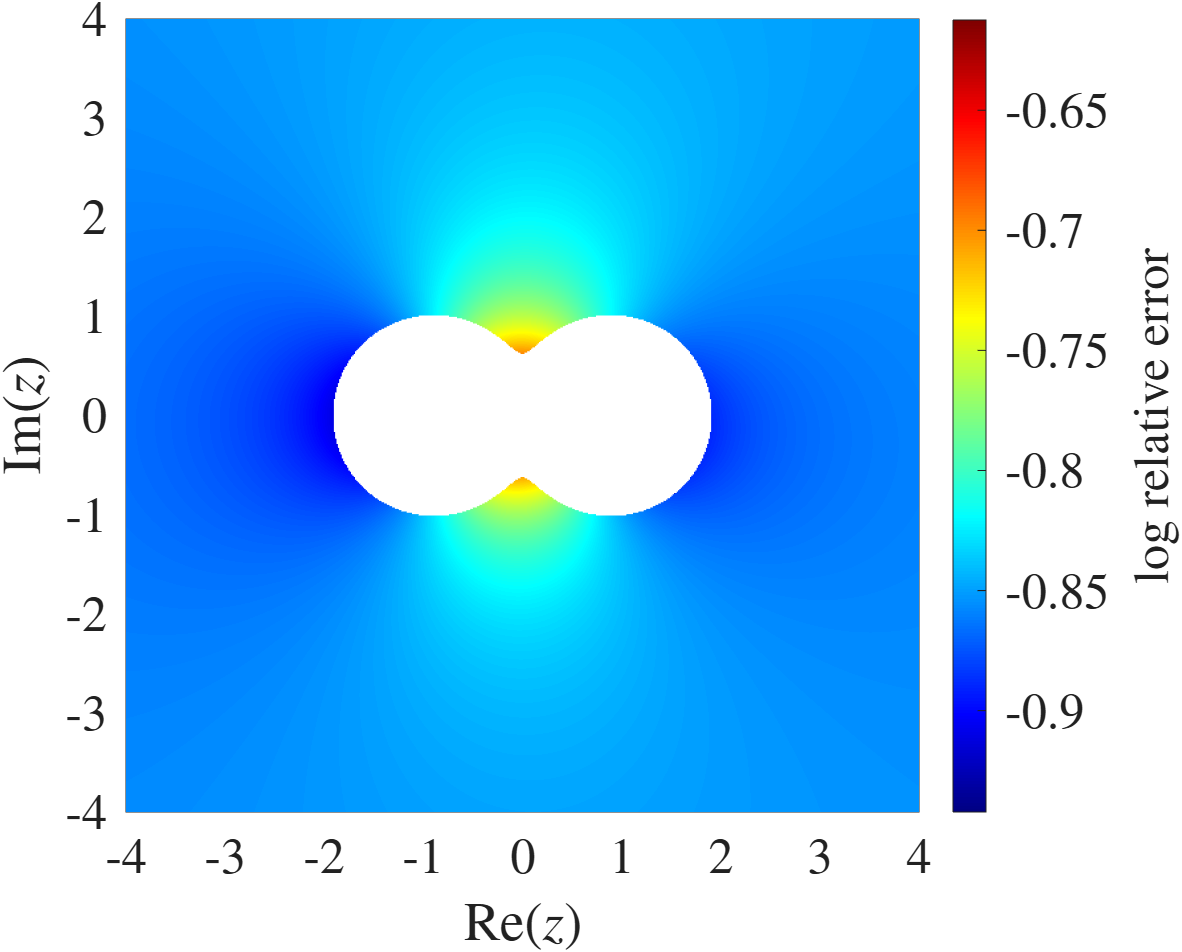}
    \caption{The logarithmic error incurred by using Algorithm 1 to calculate the electric field due to the charge distribution $\rho(z)=|z-1|^2$ supported on the Neumann oval, with residues calculated using the quotient method, when compared with AQ.}
    \label{fig:logerrorNeumannoval}
\end{figure}

We briefly remark on the mechanism by which residues are calculated in the AAA algorithm. Since August 2025, the Chebfun implementation of the AAA algorithm computes residues by a least-squares fit in which the poles are held fixed. Given the computed poles $\{p_j\}_{j=1}^{n}$, the sample points $\{Z_i\}_{i=1}^{M}$ and the corresponding function values $\{F_i\}_{i=1}^{M}$, the method forms the Cauchy matrix $C \in \mathbb{C}^{M \times n}$ with entries
\begin{equation}
C_{ij} = \frac{1}{Z_i - p_j}.
\end{equation}
The residues are then taken to be the coefficients of the Cauchy columns in the least-squares solution of
\begin{equation}
\min_{\mathbf{c}} \big|  C\mathbf{c} - \mathbf{F} \big|_2 .
\end{equation}
The old method, which we will call the \say{quotient method}, used the barycentric representation,
\begin{equation}
R = \frac{n}{d},
 \qquad
  n(z) = \sum_{j} \frac{w_j f_j}{z - z_j}, \qquad
  d(z) = \sum_{j} \frac{w_j}{z - z_j},
\end{equation}
and computed the residues as 
$c_k = n(p_k)/d'(p_k)$.
Figure \ref{fig:logerrorNeumannoval} shows the error when the quotient method is applied to the Neumann oval example in Section \ref{sec:neumannoval}. The error is considerably larger than that obtained with the least-squares method. This example is particularly demanding because the AAA algorithm approximates each double pole by a pair of nearby simple poles whose residues are large and nearly cancel. The residues must therefore be computed to high relative accuracy, since even a small relative error in each is amplified in their sum. 

\begin{figure}
  \centering
  \begin{minipage}[c]{0.38\textwidth}
    \centering
    \subfloat[]{\includegraphics[width=\linewidth]{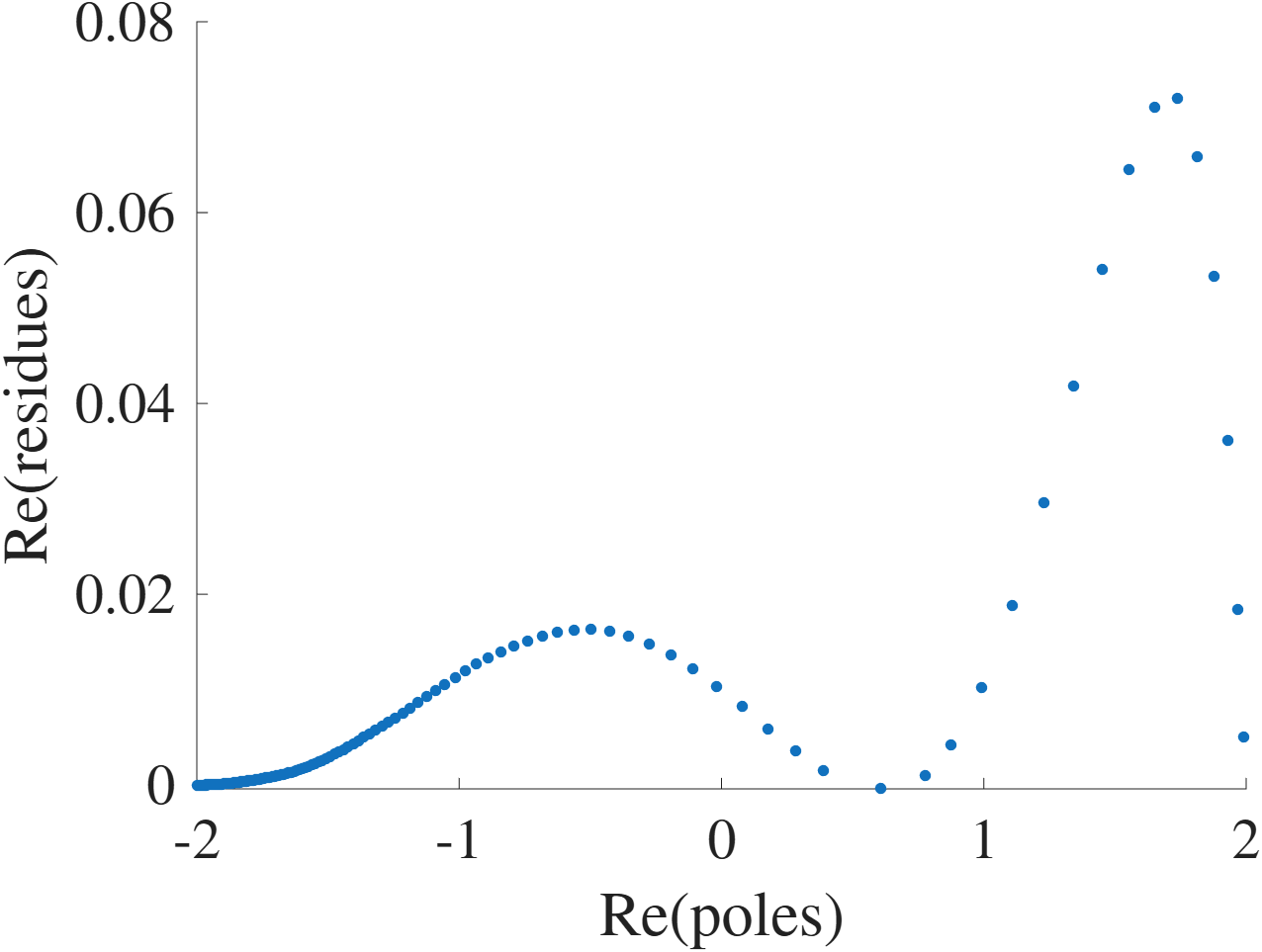}\label{fig:313a}}\\[1ex]
    \subfloat[]{\includegraphics[width=\linewidth]{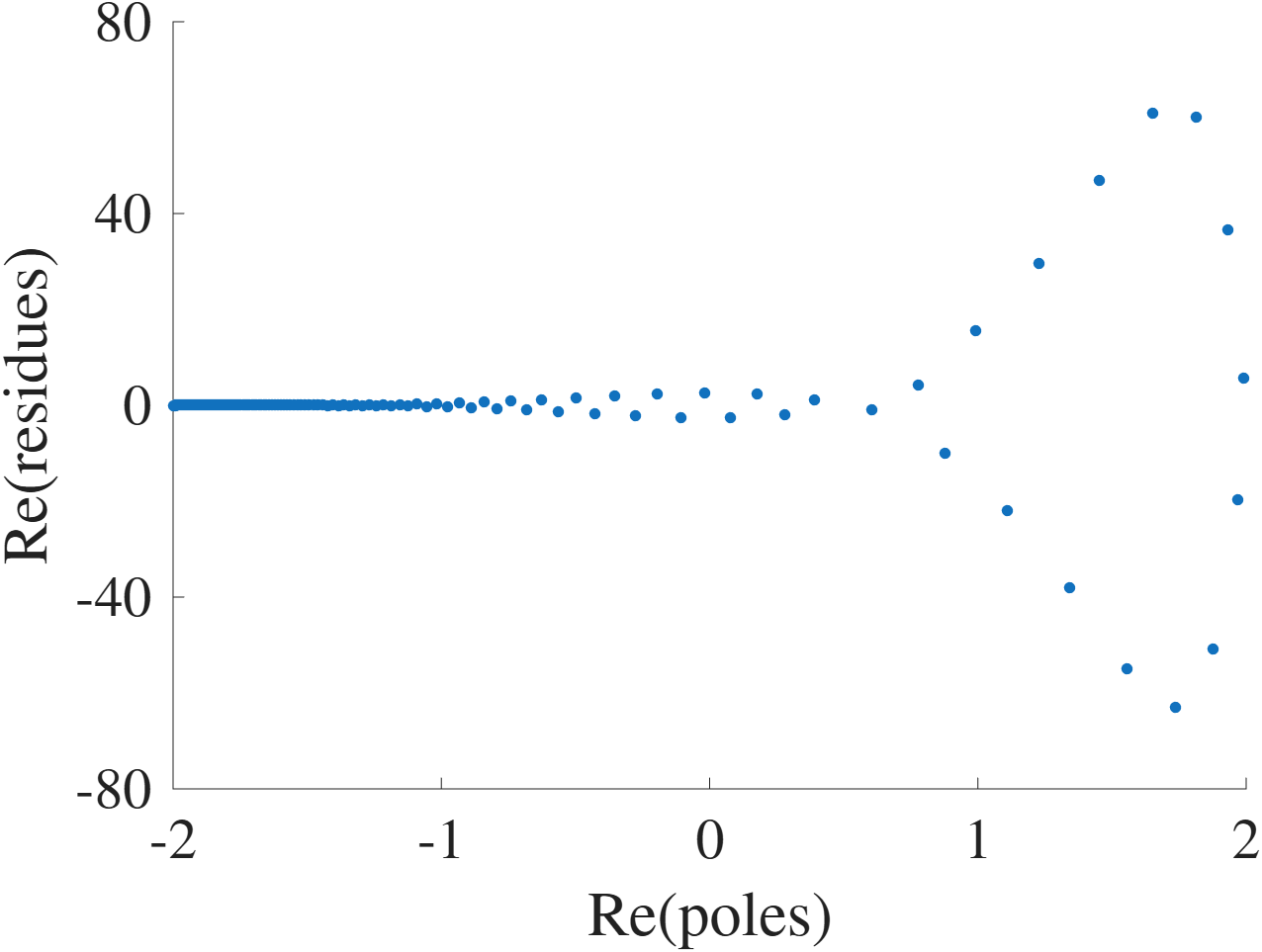}\label{fig:313b}}
  \end{minipage}%
  \hfill
  \begin{minipage}[c]{0.58\textwidth}
    \centering
    \subfloat[]{\includegraphics[width=\linewidth]{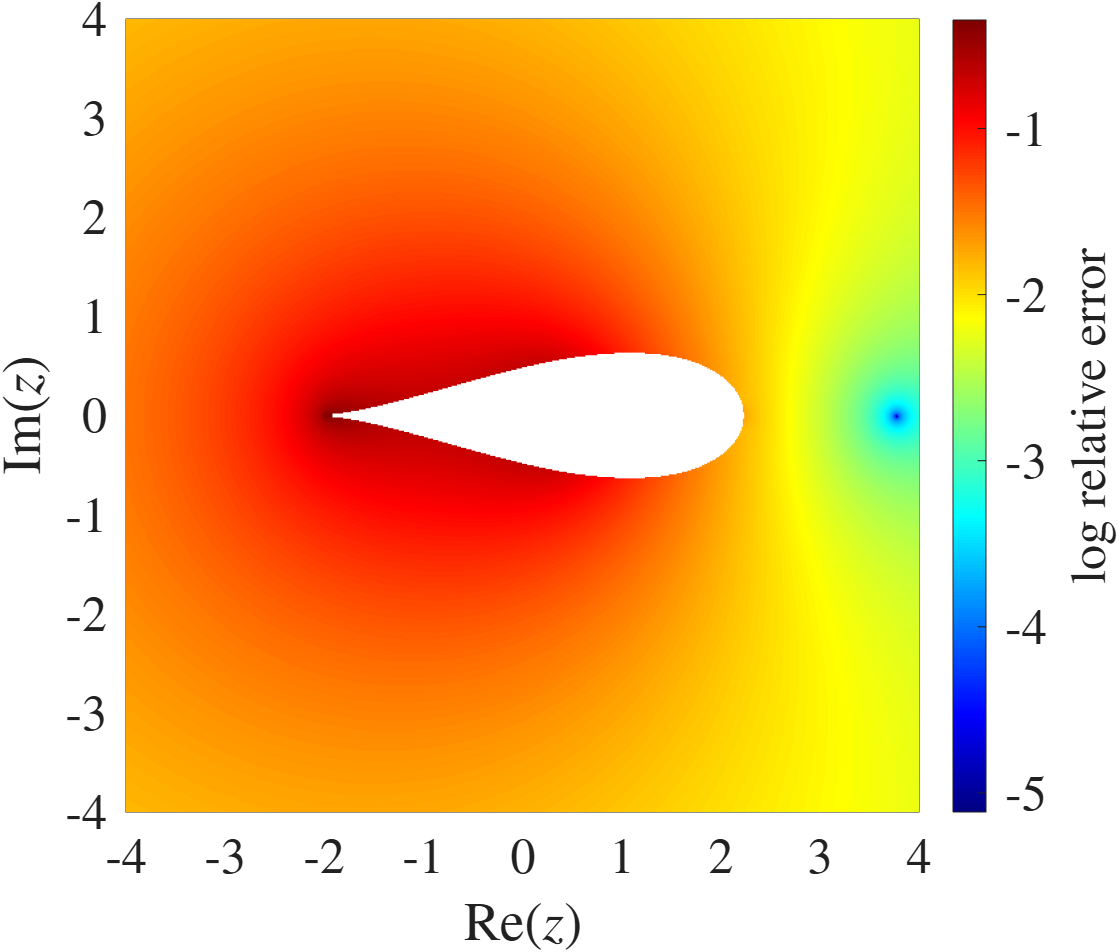}\label{fig:313c}}
  \end{minipage}
  \caption{(a) and (b) The residues and poles output by the AAA algorithm applied to the weighted Joukowsky example given in Section \ref{sec:cuspsandcorners}, for the quotient method for calculating residues and the new least-squares method, respectively. (c) The logarithmic error field due to the least-squares method.}
  \label{fig:313}
\end{figure}

However, the least-squares method suffers from inaccuracies in the examples seen in Section \ref{sec:cuspsandcorners}. Figure \ref{fig:313c} shows the error in the electric field due to the charge distribution \eqref{chargedist} supported on the Joukowsky airfoil, when the residues are computed by the least-squares method. The error is much larger than that obtained with the quotient method, which we observed in Figure \ref{fig:jkowun3}. The residues, shown in Figure \ref{fig:313b}, alternate in sign with magnitudes of up to about $60$, which suggests a loss of accuracy through cancellation. 

Surprisingly, the maximum field error is not monotonic in \texttt{mmax}: it reaches a minimum of about $10^{-6}$ at around $\texttt{mmax} = 66$, and then increases abruptly as \texttt{mmax} is increased further. A plausible explanation is that, as \texttt{mmax} increases, more poles lie far from the sample points relative to their mutual spacing. The corresponding columns $1/(Z - p_k)$ are then nearly linearly dependent, so individual residues are poorly determined by the least-squares problem even when the fit itself is accurate. The inability of the least-squares method to handle larger \texttt{mmax} here inhibits the accuracy we can obtain in the field, and is a major drawback. Further understanding of this problem is required, and is left to future work. 

\section{Discussion}
We have adapted rational approximation techniques to evaluate electric fields due to general continuous charge distributions, exploiting the analyticity of the Cauchy kernel~\eqref{Cauchykernel}. Our approach maintains much of the adaptability and accuracy of well documented numerical techniques for tackling the problem, while providing faster computation times. In particular, we reduce the electric field of charge distributions supported on 2D domains to collections of complex point charges, which provides a method for electrostatic comparisons of shapes with prescribed charge densities. 

In Section~\ref{sec:WQD}, we presented another example of a charged body with electrostatic equivalence to a point charge. Subsequent examples demonstrated the AAA algorithm's ability to output poles and residues that provide the aforementioned electrostatic equivalence for more general domains and charge distributions.

We saw that in many combinations of geometry and density, the generalised Schwarz function will not be meromorphic, which usually leads to the appearance of branch cuts. For  ellipses, in Section~\ref{sec:ellipse} we derived an approximation for the residues of the poles that represent the branch cut. This approximation serves as a reduced-order model of the electric field in its own right, without the need for the AAA algorithm. We found that the cubature rule applied to shapes with cusps and corners, usually with highest error at the cusp or corner. These cases required alterations to the methods used to calculate residues, which may require further research to obtain a more versatile algorithm that adapts to these cases.

The scope for further research using the cubature rule is wide. First, our analysis has been restricted to simply connected domains, since domains bounded by multiple closed curves would lead to an overdetermined generalised Schwarz function when defined by \eqref{genSchwarzFunc}. In the study of quadrature domains, Schottky-Klein prime functions offer an alternative to the Schwarz function for multiply connected domains \cite{springerComputingSchottkyKlein}, which may offer a viable pathway to extending our results to such domains. In \cite{harris2026multidomain}, the AAA algorithm is extended to apply to multiply connected domains. This extension uses a function $\tilde{S}$ that is equal to $\overline{z}$ on each boundary of the domain to produce poles; more analytic work is required to understand whether these poles also produce a set of electrostatically equivalent point charges.

Second, throughout the paper, the canonical example has been electric fields, but the results also apply to gravitational and magnetic fields, as well as fluid flows. The study of inverse gravimetric problems is particularly active, and there has been recent interest in using the theory of quadrature domains \cite{SMAI-JCM_2023__9__197_0}. The inverse source problem, which asks to what extent a body or density is determined by its exterior field, applies to all of these disciplines \cite{isakov1990inverse, zidarov1990inverse}. The non-uniqueness illustrated in Section \ref{sec:WQD}, where several distinct bodies are electrostatically equivalent to a point charge, is the central difficulty here. Electric fields in the natural world is another area of growing interest, especially in the context of electroreception, which is the ability of animals to detect and respond to electric fields \cite{Palmer_2024,England2025treehoppers}. Our methods are attractive in these contexts since they provide a faster method to model electric fields and offer clearer intuition into how the shape of a body and its charge distribution determine the field around it.


Finally, we remark that our method also applies to electric fields of infinite constant cross-section prisms in three dimensions. However, the use of complex variables precludes our method from being able to inform us about the electric fields produced by more complicated three-dimensional geometries.

\section*{Acknowledgments}
The authors thank Dr Samuel Harris for his valuable suggestions regarding the AAA algorithm. Claude Opus 5.5 was used to generate some code, and to assist with the rewording of some sentences. 

\section*{Funding}
The corresponding author is supported by the Engineering and Physical Sciences Research Council Doctoral Landscape Award, project reference 3103643.

\bibliographystyle{plain}
\bibliography{bibliography}


\end{document}